%% file: KLZ-balanced-equidistribution.tex
\documentclass[11pt,letterpaper,reqno]{amsart}

\usepackage[margin=1.02in]{geometry}
\usepackage[T1]{fontenc}
\usepackage[utf8]{inputenc}
\usepackage{lmodern}
\usepackage{microtype}
\usepackage{tikz-cd}

\usepackage{amssymb,mathtools,mathrsfs}
\usepackage{graphicx,booktabs,enumitem}

\usepackage{xcolor}
\usepackage{verbatim}
\definecolor{paperblue}{HTML}{124878}
\usepackage[
  colorlinks=true,
  linkcolor=paperblue,
  citecolor=paperblue,
  urlcolor=paperblue,
  linktoc=all,
  bookmarksnumbered=true,
  pdfencoding=auto,
  psdextra
]{hyperref}
\hypersetup{pdftitle={Equidistribution of periodic points for correspondences},
  pdfauthor={Lucas Kaufmann and Muhan Luo and Qi Zhou}}

\usepackage[
  backend=biber,
  style=alphabetic,
  maxnames=10,
  giveninits=true,
  sortcites=true,      
  sorting=nyt          
]{biblatex}
\renewbibmacro*{issue+date}{%
  \ifboolexpr{test {\iffieldundef{issue}} and test {\iffieldundef{year}}}
    {}
    {\printtext[parens]{\printfield{issue}\setunit*{\addspace}\usebibmacro{date}}}%
  \newunit}

\usepackage{aliascnt}
\usepackage[capitalize,nameinlink,noabbrev]{cleveref}

\input{macros.tex}
\numberwithin{equation}{section}

\newcommand{\SL}{{\rm SL}}

\title[Equidistribution of periodic points for correspondences]{Equidistribution of periodic points for balanced correspondences}

\author{Lucas Kaufmann}
\address{Université d’Orléans, Université de Tours, CNRS, IDP, UMR 7013, 45067 Orléans, France.}
\email{lucas.kaufmann@univ-orleans.fr}

\author{Muhan Luo}
\address{Université d’Orléans, Université de Tours, CNRS, IDP, UMR 7013, 45067 Orléans, France.}
\email{luomuh98@gmail.com}

\author{Qi Zhou}
\address{Department of Mathematics, National University of Singapore, Singapore 119076}
\email{e1124859@u.nus.edu}

\hypersetup{pdftitle={Equidistribution of periodic points for balanced correspondences},
  pdfauthor={Lucas Kaufmann, Muhan Luo, and Qi Zhou}}

\begin{document}

\begin{abstract}
Let $f$ be a balanced holomorphic correspondence of degree $d\ge2$ on a compact Riemann surface $X$. Suppose that some iterate of $f$ is non-weakly modular and that no critical value of either $f$ or $f^{-1}$ is periodic. We show that isolated periodic points of order $n$ of $f$ equidistribute towards $\frac12\mu^+ + \frac12\mu^-$, where $\mu^\pm$ are the canonical backward/forward invariant measures on $X$ associated to $f$. Moreover, the convergence speed is superpolynomial. If we assume moreover that the equilibrium measures $\mu^\pm$ are Hölder regular, then the convergence is exponentially fast. Our results apply in particular to matings of quadratic maps with the modular group.
\end{abstract}
\maketitle
\section{Introduction and main results}

Let $X$ be a compact connected Riemann surface. A holomorphic correspondence $f$ on $X$ is a multivalued map given by an effective one-dimensional analytic cycle $\Gamma = \sum_k \Gamma_k$ in $X\times X$, called the graph of $f$, such that the two projections $\pi_1,\pi_2$ are finite over each $\Gamma_k$. The above sum is finite and the $\Gamma_k$ are not necessarily distinct. Write $d_i(f)=\deg(\pi_i|_\Gamma):= \sum_k \deg(\pi_i|_{\Gamma_k})$ and let $f^{-1}$ denote the adjoint correspondence, whose graph is the image of $\Gamma$ by the involution $(x,y) \to (y,x)$. Correspondences can be composed and iterated. If $\Gamma_n$ denotes the graph of $f^n$, one has $d_i(f^n) = d_i(f)^n$ for every $n \geq 1$ and $i=1,2$. We say that $f$ is \emph{balanced} if $d_1(f)=d_2(f)$, and unbalanced otherwise.

When $d_1(f) < d_2(f)$ there exists a canonical probability measure $\mu$ on $X$ that is backward invariant. More precisely, $\mu$ satisfies  $f^* \mu = d_2(f) \mu$ and $d_2(f)^{-n}(f^n)^*\omega\to\mu$ weakly as $n \to \infty$, where $\omega$ is any smooth volume form on $X$ of mass one.  Moreover, iterated pre-images of generic points and repelling periodic points equidistribute towards $\mu$. See \cite{dinh:SMF} for more details. When $d_1(f) > d_2(f)$, the same results apply to $f^{-1}$ and we obtain a canonical forward invariant measure.

In the balanced case, the picture is rather different. For modular
correspondences, $X$ is equipped with an invariant volume form and
the local branches are isometries, see \cite{clozel-ullmo,mok:correspondences}. In particular, all periodic points
are neutral. In a complementary direction, Dinh, Wu and the first-named
author introduced in \cite{DKW20} the notion of weak modularity
(see the definition below) and showed that, when $f$ is not weakly
modular, the backward and forward dynamics admit canonical limiting
distributions $\mu^+$ and $\mu^-$, respectively. In this setting,
expanding and contracting behaviours coexist, leading to a dynamical
picture that differs substantially from both the unbalanced and the
modular cases. Under additional assumptions on the critical points,
the preimages (resp.\ images) of any point of $X$ equidistribute
towards $\mu^+$ (resp.\ $\mu^-$). Moreover, this equidistribution
is exponentially fast in a suitable sense;
see \cref{prop:equidistribution} below.

For rational maps on the Riemann sphere \cite{Lyubich83ETDS} and,
more generally, for unbalanced correspondences
\cite{dinh:SMF, dinh:suites}, periodic points are known to
equidistribute towards the canonical equilibrium measure. In the balanced setting, equidistribution of periodic
points had been established (without estimates on the rate of
convergence) only for modular correspondences \cite{dinh:modular}
and certain matings of quadratic maps with the modular group
\cite{Matus24}. Interestingly, both classes of correspondences
are weakly modular. However, the latter cease to be weakly modular
upon passing to a suitable iterate, see \cref{sec:matings}. For non-weakly modular correspondences, denoting $d_1(f) = d_2(f) =d$, the currents $d^{-n}[\Gamma_n]$ converge to
$\pi_1^*\mu^++\pi_2^*\mu^-$
(see \cite[Proposition~3.11]{DKW20} and
\cite[Theorem~1.2]{Luo25PAMS} for a quantitative version).
Since periodic points arise from the intersection of $\Gamma_n$
with the diagonal $\Delta$ in $X\times X$, this convergence suggests
that periodic points should equidistribute towards $\mu^++\mu^-$.
In this work, we confirm this expectation and, moreover, establish
precise quantitative equidistribution results.

\smallskip

Following \cite{DKW20}, we say that a correspondence is \emph{weakly modular} if there exist probability measures $m_1,m_2$ on $X$ such that $(\pi_1|_\Gamma)^*m_1=(\pi_2|_\Gamma)^*m_2$ on $\Gamma$. For an irreducible  germ $B$ of $\Gamma$ at $p$, let $e_i(B,p)$ be its local intersection multiplicity with the fiber of $\pi_i$ through $p$. Let $B_i$ consist of the values $\pi_i(p)$ for which some germ of $\Gamma$ has $e_i(B,p)>1$. A point $x\in X$ is periodic if $(x,x)\in\operatorname{supp}\Gamma_n$ for some $n\ge1$. The following notions already appear in \cite{DKW20,DKW21}.
\begin{definition*}
    Let $f$ be a balanced correspondence on $X$. 
    \begin{enumerate}
    
    \item We say that $f$ is \emph{eventually non-weakly modular} if $f^k$ is not weakly modular for some $k\ge1$.
     \item We say that $f$ is \emph{critically aperiodic} if no point in $B_1\cup B_2$ is periodic for $f$ or $f^{-1}$.
\end{enumerate}
\end{definition*}

Let $\omega$ be a smooth $2$-form on $X$ of volume one. If $f$ is eventually non-weakly modular, it is easy to show, following \cite{DKW20},  that there exist two canonical probability measures $\mu^\pm$ such that
\[
  d^{-n}(f^n)^*\omega\longrightarrow\mu^+,
  \qquad d^{-n}(f^n)_*\omega\longrightarrow\mu^- ,
\]
where the convergence is in the current sense. Moreover, $\mu^\pm$ are independent of the choice of $\omega$. See \cref{prop:equidistribution} for the details.

For $\gamma>0$, we denote by $\mathbf R_{n,\gamma}$
(resp. $\mathbf A_{n,\gamma}$) the set of isolated periodic points
of order $n$ at which some local branch of $f^n$ has a multiplier
of modulus at least $e^{\gamma n}$ (resp. at most $e^{-\gamma n}$). These sets are not necessarily disjoint. Denote by $\mathbf P_n$ the set of isolated periodic points of order $n$ and by $\mathbf R_n$ (resp. $\mathbf A_n$) the repelling (resp. attracting) ones.
See \cref{subsec:multipliers} for the precise definitions and
multiplicity conventions. In the statement below and throughout this article, all sums,
cardinalities, etc., are taken with multiplicities.

\begin{mainthm}\label{thm:main}
Let $f$ be a balanced holomorphic correspondence of degree $d \geq 2$ on a compact Riemann surface $X$. Assume that $f$ is eventually non-weakly modular and critically aperiodic. Let $\mu^\pm$ be the associated canonical measures. There exists $\chi>0$ such that for every $0<\gamma<\chi$, $0<\alpha\le1$, and any $p>0$, the following assertions hold.
\begin{enumerate}
    \item We have that $\#\mathbf A_{n, \gamma} = d^n+O_{p,\gamma}(d^n n^{-p})$, $\#\mathbf R_{n, \gamma} = d^n+O_{p,\gamma}(d^n n^{-p})$ and
\[
 0\le \#\mathbf P_n-\#\mathbf R_{n,\gamma}-\# \mathbf A_{n,\gamma}
       \le C_{p,\gamma}d^n n^{-p}.
\]
for some constant $C_{p,\gamma} >0$.

\item There exists a constant $C_{p,\alpha,\gamma} >0$ such that

\begin{equation}\label{eq:main}
 \Big| \Big\langle  \frac{1}{d^n}\sum_{x \in \mathbf A_{n,\gamma}} \delta_x-\mu^-, \varphi \Big \rangle \Big|  
 \le C_{p,\alpha,\gamma}\, \frac{ \|\varphi\|_{\mathscr C^\alpha}}{n^{p}} .
\end{equation}
and
\begin{equation}\label{eq:main2}
 \Big| \Big\langle  \frac{1}{d^n}\sum_{x \in \mathbf R_{n,\gamma}} \delta_x-\mu^+, \varphi \Big \rangle \Big|\le C_{p,\alpha,\gamma}\, \frac{ \|\varphi\|_{\mathscr C^\alpha}}{n^{p}} .
\end{equation}

for every function $\varphi \in \mathscr C^\alpha(X)$. The same conclusions hold for $\mathbf R_n$ and $\mathbf A_n$.
\end{enumerate}

\end{mainthm}

The constant $\chi$ in the above statement is not explicit. It depends on the contraction rate of a certain transfer operator associated with $f$, introduced in \cref{sec:graphs}.

\begin{mainthm}\label{thm:all}
Let $f$ be as in \cref{thm:main}. The isolated periodic points of $f$ of order $n$ equidistribute towards $\frac12 (\mu^+ + \mu^-)$ with a superpolynomial rate. More precisely,  for every $p>0$ and $0<\alpha\le1$, there exists a constant $C_{p,\alpha} >0$ such that for all $\varphi \in \mathscr C^\alpha(X)$, one has
$$ \Big| \Big\langle  \frac{1}{2d^n}\sum_{x \in \mathbf P_n} \delta_x- \frac12 (\mu^+ + \mu^-), \varphi \Big \rangle \Big|\le C_{p,\alpha} \, \frac{ \|\varphi\|_{\mathscr C^\alpha}}{n^{p}}.$$
\end{mainthm}
We observe that under the assumptions of \cref{thm:main} and \cref{thm:all}, when $B_1 \cup B_2$ is non-empty, every periodic point is isolated. See \cref{rmk:diagonal-multiplicity} below. 

\medskip

The superpolynomial speed of convergence in \cref{thm:main}
and \cref{thm:all} comes from the regularity of the equilibrium
measures $\mu^\pm$. In the general setting considered here,
the regularity estimates we obtain are of
log-H\"older type. See \cref{prop:regularity}. However, in several interesting situations,
the measures $\mu^\pm$ are actually H\"older regular. This is
the case, for instance, for correspondences associated with
finitely generated non-elementary groups of automorphisms of
$\mathbb P^1$ (see \cite{DKW21}) and for the family of matings studied by Bullett
and Lomonaco \cite{bullet-lomonaco-inventiones} trated in \cref{sec:matings} (see \cref{blm:holder}). In this case, our proof
yields an exponential speed of convergence.
\begin{mainthm} \label{thm:exponential}
Let $f$ be as in \cref{thm:main}. Assume in addition that
$\mu^\pm$ are H\"older regular, i.e., there exist constants
$C,\delta>0$ such that
\[
 \mu^\pm(\B(x,r))\leq Cr^\delta
\]
for every $x\in X$ and every $0<r<1$. Then all the conclusions
of \cref{thm:main} and \cref{thm:all} hold with exponential
speed of convergence. More precisely, there exists
$0<\theta<1$ such that, for every $0<\alpha\leq 1$, the
estimates therein hold with $C_{p,\alpha}n^{-p}$ replaced
by $C_\alpha\theta^{\alpha n}$.
\end{mainthm}

We illustrate our results by applying them to the family of holomorphic correspondences $F_a$
studied by Bullett and Lomonaco \cite{bullet-lomonaco-inventiones}, arising from
matings between quadratic rational maps and the modular group. The basic definitions and properties of these matings are recalled in \cref{sec:matings}. Our results yield the following theorem. See \cref{thm:blm-equidistribution} for the precise statement.

\begin{mainthm} \label{thm:blm-intro}
For every non-superstable parameter $a$ in the Klein combination
locus, the attracting and repelling periodic points of $F_a$
equidistribute with exponential speed towards $\mu^-$ and $\mu^+$ respectively. Moreover, the periodic points
of $F_a$ equidistribute exponentially fast towards $\frac12 (\mu^+ + \mu^-)$.
\end{mainthm}

This gives a quantitative version of the equidistribution
theorem of Matus de la Parra \cite{Matus24}. The superstable parameters introduced in the above work, form a countable set and correspond
to the centers of the hyperbolic components of the Mandelbrot
set under the homeomorphism between the Mandelbrot set and
the modular Mandelbrot set. We expect that this condition is not necessary, but it is used in our proof because non-superstable parameters correspond precisely to the critically aperiodic correspondences in this family. We refer to \cref{sec:matings}
for the precise statement and its proof.

\medskip

\noindent\textbf{Overview of the proof.}
The proof of our main results is inspired by the recent work
of de Th\'elin, Dinh and the first named author \cite{DDK25}
on the quantitative equidistribution of periodic points of
endomorphisms of projective spaces. The main idea is to partition
$X$ into cells of exponentially small diameter and to construct
attracting and repelling periodic points by composing ``good''
branches of $f^k$ and $f^{n-k}$, where $k=\lfloor n/2\rfloor$. Defining a suitable notion of good branches and providing an estimate on the number of such
branches is a key technical part of the work. This estimate relies on the spectral properties of the action
of $f$ on $(1,0)$-forms and related transfer operators (see \cref{sec:graphs}). Combining this
estimate with the equidistribution of images and preimages
(\cref{prop:equidistribution}) allows us to control the number
of periodic points in the cells. A crucial role is played by
the regularity of the equilibrium measures $\mu^\pm$, which
determines the speed of convergence in our results and for
which we obtain estimates of log-H\"older type (\cref{prop:regularity}).

\medskip

\noindent \textbf{AI statement.} OpenAI’s ChatGPT was used in the final stages of this project for mathematical discussions and verification of our arguments. The first part of the project began in March 2024, while the last part (\cref{sec:matings}) began in September 2025. The overall strategy and many of the intermediate results had been established prior to the use of ChatGPT. One of the main difficulties in our approach was to control the number of good forward and backward branches (with small and large derivatives, respectively), particularly because these branches may coexist, as the supports of $\mu^+$ and $\mu^-$ are not necessarily disjoint. After being provided with our preliminary drafts, ChatGPT suggested considering what we now call the geometric mean volume, without explicitly naming it as such. This quantity turned out to be the appropriate tool for controlling the number of good branches. The suggested arguments have been thoroughly rewritten by the authors.

\medskip

\noindent \textbf{Acknowledgements.}  M. Luo and Q. Zhou would like to thank T.-C. Dinh for fruitful discussions. L. Kaufmann and M. Luo are funded by the French National Research Agency under
the project DynAtrois (ANR-24-CE40-1163). Q. Zhou is supported by NUS President’s Graduate Fellowship.

\section{Preliminaries}

Throughout this work, $f$ will denote a balanced correspondence on the compact Riemann surface $X$ of degree $d_1(f) = d_2(f) = d \geq 2$. We refer to \cite{DKW20} for some of the basic notions used here (composition, pullback, etc.).

\subsection{The canonical measures $\mu^+$ and $\mu^-$}

For a bounded function $\varphi \colon X\to\R$, we define
\[
 \Lambda_+ \varphi(x):=\frac1d f_* \varphi(x)
 =\frac1d\sum_{y\in f^{-1}(x)} \varphi(y)
 \qquad\text{and}\qquad
 \Lambda_-\varphi(x):=\frac1d f^*\varphi(x)
 =\frac1d\sum_{y\in f(x)}\varphi(y),
\]
where the sums take multiplicities into account.  Since both degrees of $f$ are equal
to $d$, these operators preserve constants and satisfy
$\|\Lambda_\pm \varphi\|_\infty\leq\|\varphi\|_\infty$. 

Consider the space 
$$L^2_{(1,0)} := \big\{\phi : \phi \text{ is  a } (1,0) \text{-form on } X \text{ with } L^2 \text{ coefficients} \big\}.$$
Observe that if  $\phi \in L^2_{(1,0)}$, then  $i \phi \wedge \overline \phi$ is a positive $(1,1)$-form with $L^1$ coefficients. Therefore, we can equip $L^2_{(1,0)}$ with the norm
\begin{equation} \label{eq:L2norm}
\|\phi\|_{L^2} = \Big( \int_X i \phi \wedge \overline \phi \Big)^{1/2}.
\end{equation}

 For a measurable function $\varphi \colon X\to\R$ we define
$$\|\varphi \|_{W^{1,2}} := \Big| \int_X  \varphi  \, \omega \Big| + \|\partial \varphi \|_{L^2}$$ 
and we let $W^{1,2}$ be the space of functions with finite  $\|\cdot\|_{W^{1,2}}$ norm.  It follows from the Cauchy-Schwarz inequality that $\Lambda_\pm$ defines a bounded operator on $W^{1,2}$, see \cite{DKW20}.

\begin{proposition}\label{prop:equidistribution}
Let $f$ be a balanced holomorphic correspondence on $X$. Assume that $f$ is eventually non-weakly modular. There are probability measures $\mu^+,\mu^-$ on $X$ such that $f^*\mu^+=d\mu^+$, $f_*\mu^-=d\mu^-$, and
$d^{-n}(f^n)^*\eta\to\mu^+$, $d^{-n}(f^n)_*\eta\to\mu^-$ for every smooth $(1,1)$-form $\eta$ on $X$ with $\int_X \eta = 1$. Moreover, the convergence is exponentially fast in $W^{1,2}$-norm.

Assume moreover that $f$ is critically aperiodic. Then, there exists
$0<\lambda<1$ such that, for $0<\alpha\leq1$, $n\geq0$, and any $\varphi \in \mathscr C^\alpha(X)$ one has
\begin{equation}\label{eq:exp-mixing}
  \big\|\Lambda_\pm^n \varphi- \langle\mu^\pm,\varphi \rangle\big\|_\infty
       \leq C_\alpha\lambda^{\alpha n}\|\varphi\|_{\mathscr C^\alpha}
\end{equation}
for some constant $C_\alpha >0$.
\end{proposition}
 \begin{proof}
 The proof follows easily from Theorems 1.1 and 1.2 in \cite{DKW20}. We give the details for completeness.
Let $k\geq 1$ be such that $g:=f^k$ is non-weakly modular. We give the
proof for $\mu^+$, the proof for $\mu^-$ being the same with $f$ replaced
by $f^{-1}$. For each $n\geq 0$, write $n=km+r$ with $0\leq r<k$. Since $g$ has degree $d^k$, \cite[Theorem 1.1]{DKW20} gives $d^{-km}(f^{km})^*\eta\to\mu^+$ as $m \to \infty$ for every smooth
$(1,1)$-form $\eta$ of integral one, exponentially fast with respect to the $W^{1,2}$-norm. By the density of smooth forms in the space of $L^1$-forms, the same holds for
$L^1$ forms, since $\|d^{-1}f^*\eta\|_{L^1}\leq\|\eta\|_{L^1}$. 
For each $0\leq r<k$, the form $d^{-r}(f^r)^*\eta$ has $L^1$ coefficients and has
integral one. Keeping $r$ fixed and letting $m\to\infty$, we obtain
$$
d^{-(km+r)}(f^{km+r})^*\eta
=d^{-km}(f^{km})^*\bigl(d^{-r}(f^r)^*\eta\bigr)
\longrightarrow\mu^+.
$$
Since there are only $k$ possible values of $r$, it follows that
$d^{-n}(f^n)^{*}\eta\to\mu^+$ as $n\to\infty$. This proves the first part of the proposition.

Assume now that no point of $B_1\cup B_2$ is periodic. By
\cite[Lemma~4.3]{DKW20}, the local degrees of the germs of $f^n$ are
bounded independently of $n$. In particular, the same bound holds for
the local degrees of $g^m=f^{km}$. Applying the proof of \cite[Theorem~1.2]{DKW20} to $g$  yields
$$
\big\|\Lambda_+^{km}\varphi-\langle\mu^+,\varphi\rangle\big\|_\infty
\leq C'_\alpha\rho^{\alpha m}\|\varphi\|_{\mathscr C^\alpha}
$$
for some $0<\rho<1$ and $C'_\alpha >0$. Since $\Lambda_+^r$ preserves constants and
satisfies $\|\Lambda_+^r u\|_\infty\leq\|u\|_\infty$ for every bounded
function $u$, we have
$$
\big\|\Lambda_+^n \varphi-\langle\mu^+,\varphi\rangle\big\|_\infty
\leq \big\|\Lambda_+^{km}\varphi-\langle\mu^+,\varphi\rangle\big\|_\infty
\leq C'_\alpha\rho^{\alpha m}\|\varphi\|_{\mathscr C^\alpha}.
$$
Set $\lambda=\rho^{1/k}$ and
$C_\alpha:=C'_\alpha\lambda^{-\alpha(k-1)}$.
Since $r\leq k-1$, we have $ C'_\alpha\rho^{\alpha m}
=C'_\alpha\lambda^{-\alpha r}\lambda^{\alpha n}
\leq C_\alpha\lambda^{\alpha n}$, thus giving  \eqref{eq:exp-mixing}.
\end{proof}

By duality, \eqref{eq:exp-mixing} says that, for every $x$ we have that
$$\frac{1}{d^n} \sum_{z \in f^{-n}(x)} \delta_z \longrightarrow \mu^+ \quad \text{and} \quad \frac{1}{d^n} \sum_{z \in f^{n}(x)} \delta_z \longrightarrow \mu^- $$
exponentially fast as $n \to \infty$.

\subsection{The regularity function}

In this section we show that the measures $\mu^\pm$ are log-Hölder regular in a suitable sense. We refer to \cite{dinh-wu} for a similar property in the unbalanced case. In some particular cases, for example for correspondences associated with finitely generated non-elementary subgroups of $\SL_2(\C)$, the associated measures are Hölder regular, see \cite{DKW21}. This is also the case for the matings studied in \cref{sec:matings}, see \cref{blm:holder}.

\begin{definition} \label{def:measure-regularity}
Let $f$ be an eventually non-weakly modular correspondence and $\mu^\pm$ the associated canonical measures. The \emph{measure regularity function} associated with $f$ is the function
\[
 \Omega(r):= \max \big(\Omega^+(r),\Omega^-(r)\big), \quad \text{where}\quad \Omega^\pm(r): = \sup_{x\in X}\mu^\pm\big(B(x,r)\big).
\]
\end{definition}

\begin{proposition}\label{prop:regularity}
Assume $f$ is eventually non-weakly modular and critically aperiodic, and let $\Omega$ be as above. Then, for every $p>0$ there is $C_p$ such that
\begin{equation}\label{eq:small-balls}
 \Omega(r)\leq C_p(1+|\log r|)^{-p},\qquad 0<r\leq\tfrac12 .
\end{equation}
\end{proposition}

\begin{proof}
We will provide the estimate for $\mu^+$, the one for $\mu^-$ being the same
with $f$ replaced by $f^{-1}$. Fix $x\in X$ and $r>0$ sufficiently small. One can choose a smooth function $\chi_r$ such that
$0\leq \chi_r \leq 1$, $\chi_r \equiv 1$ over $\B(x,r)$,  $\chi_r \equiv 0$ outside $\B(x,2r)$
and $\|\d  \chi_r\|_\infty\lesssim r^{-1}$. Since the area of $\supp \chi_r$ is $\lesssim r^2$, it follows that $\|\chi_r\|_{W^{1,2}}$ is bounded uniformly in $x$
and $r$.

By the first part of Proposition~\ref{prop:equidistribution}, there exist $0<\lambda<1$ and $C>0$ such that, for every
$n\geq 0$,
\begin{equation} \label{eq:mu-ball}
\mu^+(B(x,r))\leq \langle\mu^+,\chi_r\rangle
\leq \int_X \big(\Lambda_+^n \chi_r \big)\,\omega+C\lambda^n.    
\end{equation}

Since no point of $B_1$ is periodic by assumption, the local degrees of the germs
of $f^n$ with respect to the first projection are bounded by some
constant $\delta>1$ independent of $n$, see \cite[Lemma 4.2]{DKW20}. By the {\L}ojasiewicz inequality (cf. \cite[Lemma 4.3]{DKW20}), for every $\ell\geq 1$, there
exists a constant $A_\ell\geq 1$ such that, for every $a,b\in X$,
we can write
\begin{equation} \label{eq:lojasiewicz}
f^\ell(a)=\{a_1,\ldots,a_{d^\ell}\} \text{ and }
f^\ell(b)=\{b_1,\ldots,b_{d^\ell}\}, \quad \text{with} \quad \dist(a_i,b_i)
\leq A_\ell\dist(a,b)^{1/\delta},    
\end{equation}
where the points are counted with multiplicity. Observe that, although the constant $A_\ell$ may depend on $\ell$,
the exponent $1/\delta$ is independent of $\ell$.

\medskip

\noindent \underline{\textit{Claim:}} Fix $\ell\geq 1$. There exists a constant $C_\ell >0$ depending only on $\ell$ such that, for every $m\geq 1$, we have
$$
\int_X \big(\Lambda_+^{\ell m} \chi_r\big)\,\omega
\leq C_\ell d^{\ell m}(2r)^{2\delta^{-m}}.
$$

\medskip

\noindent \textit{Proof of claim:} Since $0\leq \chi_r\leq 1$ and $\chi_r$ is supported in $B(x,2r)$,
we have $0\leq\Lambda_+^{\ell m} \chi_r
\leq \mathbf 1_{f^{\ell m}(B(x,2r))}$.
It therefore suffices to estimate the area of $f^{\ell m}(B(x,2r))$ with respect to $\omega$.
Iterating \eqref{eq:lojasiewicz}, we obtain
$$
f^{\ell m}(B(x,2r))
\subseteq\bigcup_{z\in f^{\ell m}(x)}
B\big(z,C_\ell(2r)^{\delta^{-m}}\big),
$$
where $C_\ell:=A_\ell^{\delta/(\delta-1)}$ is independent 
of $m$. Here, we have used the bound
$A_\ell^{1+\delta^{-1}+\cdots+\delta^{-(m-1)}}
\leq A_\ell^{\delta/(\delta-1)}$. Since $f^{\ell m}(x)$ contains at most $d^{\ell m}$ points and
the area of a ball of radius $s$ is $\lesssim s^2$, the claim follows. \hfill $\square$

\medskip

From \eqref{eq:mu-ball} and the above claim, we obtain
$$
\mu^+(B(x,r))
\leq C_\ell d^{\ell m}(2r)^{2\delta^{-m}}+C\lambda^{\ell m}.
$$
Fix $p>0$ and choose $\ell$ sufficiently large so that
$\lambda^\ell\leq \delta^{-2p}$. This is possible since $\delta$ is
independent of $\ell$.  

Set $R=|\log(2r)|$. Since $r >0$ is small,  $R$ is
large. Take
$$
m=\left\lfloor\frac{\log R}{2\log \delta}\right\rfloor.
$$
Then $\delta^{-1}\sqrt R\leq \delta^m\leq\sqrt R$, and hence
$$
d^{\ell m}(2r)^{2\delta^{-m}}
\leq R^{\frac{\ell\log d}{2\log \delta}}e^{-2\sqrt R}
\lesssim R^{-p},
$$
while
$$
\lambda^{\ell m}\leq \delta^{-2pm}\leq \delta^{2p}R^{-p}.
$$
We conclude that $\mu^+(B(x,r)) \leq C_p^+ (1+|\log r|)^{-p}$ for some constant $C_p^+ >0$
uniformly in $x$ and $r$. The same argument applies to $\mu^-$, yielding \eqref{eq:small-balls}.
\end{proof}

\subsection{Isolated periodic points, multiplicity and multipliers} \label{subsec:multipliers}

Let $\Gamma_n$ be the graph of $f^n$. Write $\Gamma_n=\sum_k m^k_n \Gamma^k_n $, where $\Gamma^k_n$ are distinct irreducible components and $m^k_n\in \mathbb{N}^*$. Let $\Gamma'_n$ be the sum of irreducible components $\Gamma^k_n$ which are different from $\Delta$,  with multiplicity. One might have $\Gamma'_n = \Gamma_n$ if  $f^n$ has no local branch equal to the identity. For each $p\in \Gamma_n$ (resp. $p \in \Gamma'_n$), let $ \mathscr B_n(p) $ (resp. $\mathscr B'_n(p)$) denote the set of irreducible local branches of $\Gamma_n$ (resp. $\Gamma'_n$) at $p$. Clearly, $\mathscr B'_n(p)$ is a subset of $\mathscr B_n(p)$. For $B\in \mathscr B_n(p) $, we define its \emph{branch multiplicity} by $m_B:=m_n^k$, where $\Gamma_n^k$ is the unique component of $\Gamma_n$ containing $B$. For each $p=(x,x)\in \Gamma_n'\cap\Delta$, let $i_p(B, \Delta)$ be the local intersection multiplicity of $B$ and $\Delta$ at $p$ when $B \in \mathscr B_n'(p)$. In our case, \(i_p(B,\Delta)\) is nothing but the local degree at \(p\) of the restriction to \(B\) of a local defining function of \(\Delta\).

Let $\widetilde{\mathbf P}_n$ be the set of pairs $(x,B)$
with $p=(x,x)\in\Gamma_n'\cap\Delta$ and $B\in\mathscr B_n'(p)$,
where each pair is counted with multiplicity $m_B\,i_p(B,\Delta)$.
Denote by $\mathbf P_n$ its image in $X$ under the projection
$\pi:(x,B)\mapsto x$, counting multiplicities.\footnote{For
instance, suppose that $f$ is a correspondence on $\mathbb P^1$
and that $\Gamma_n'=5\Gamma_g+R$, where $\Gamma_g$ is the graph
of the map $g(z)=z+z^2$ and $R$ is an effective cycle having
no component in common with $\Gamma_g$. The local intersection
multiplicity of $\Gamma_g$ and $\Delta$ at $(0,0)$ is $2$.
Thus, $5\Gamma_g$ contributes $5\cdot 2=10$ to the multiplicity
of $0$ in $\mathbf P_n$.}
The order $n$ need not be minimal.

Assume that $f$ is critically aperiodic. Then, for each
$(x,B)\in\widetilde{\mathbf P}_n$, the branch $B$ is the graph
of a local biholomorphism $\varphi_B$ fixing $x$. We denote its
multiplier by $\lambda(x,B):=\varphi_B'(x)$. For each $\gamma>0$,
set
\[
  \widetilde{\mathbf R}_{n,\gamma}
  :=\{(x,B)\in\widetilde{\mathbf P}_n:
  |\lambda(x,B)|\geq e^{\gamma n}\},
  \qquad
  \widetilde{\mathbf A}_{n,\gamma}
  :=\{(x,B)\in\widetilde{\mathbf P}_n:
  |\lambda(x,B)|\leq e^{-\gamma n}\},
\]
and
\[
  \mathbf R_{n,\gamma}:=\pi(\widetilde{\mathbf R}_{n,\gamma}),
  \qquad
  \mathbf A_{n,\gamma}:=\pi(\widetilde{\mathbf A}_{n,\gamma}),
\]
where the images are taken with multiplicities. The sets $\mathbf R_{n,\gamma}$ and $\mathbf A_{n,\gamma}$ might not be disjoint. Observe that
for every $(x,B)\in\widetilde{\mathbf R}_{n,\gamma}
\cup\widetilde{\mathbf A}_{n,\gamma}$, the branch $B$ intersects
$\Delta$ transversely at $p=(x,x)$, so that such a pair is
counted with multiplicity $m_B$.

Since we count each point in $\mathbf R_{n,\gamma}$ and
$\mathbf A_{n,\gamma}$ with  multiplicities, we have with our convention that
\[
 \#\mathbf R_{n,\gamma}=\#\widetilde{\mathbf R}_{n,\gamma}
 \qquad\text{and}\qquad
 \#\mathbf A_{n,\gamma}=\#\widetilde{\mathbf A}_{n,\gamma}.
\]

In particular, we have
\begin{equation} \label{eq:A+R}
    \#\mathbf A_{n,\gamma}
 +\#\mathbf R_{n,\gamma}
 \leq\#\mathbf P_n. 
\end{equation}

\subsection{Ramification growth}

In order to control the number of good branches in \cref{sec:branches}, we will need to estimate the growth of ramification points of the two projections restricted to the graph of $f^n$.

\begin{definition} \label{def:ramification-numbers}
Let $\Gamma_n$, $\mathscr B_n(p)$ and $m_B$ be as above. Given $p\in \Gamma_n$ and $B\in \mathscr B_n(p)$, let $e_i(B)$ denote the local degree of $\pi_i|_B$ at $p$, for $i=1,2$. We define
$$
r_{i,n}:=\sum_{p\in\Gamma_n}\ \sum_{B\in\mathscr B_n(p)}
m_B\bigl(e_i(B)-1\bigr).
$$
Observe that only finitely many terms in the last sum are nonzero.
\end{definition}

The following lemma estimates the growth of the above indices. A similar ramification estimate appears in the proof of
\cite[Lemma~4.4]{dujardin:laminar}.

\begin{lemma}\label{lem:endpoint-ramification}
There is a constant $M >0$ such that
\[
   r_{1,n}+r_{2,n}\le Mn d^{n-1},\qquad n\ge1.
\]
\end{lemma}

\begin{proof}
We only need to estimate $r_{1,n}$, since the same argument will apply
to $r_{2,n}$ with $f$ replaced by $f^{-1}$. We will show that
\begin{equation}\label{eq:ramification-induction}
r_{1,n+1}\leq d\,r_{1,n}+d^n r_{1,1}, \qquad n\geq 1.
\end{equation}
The desired result will then follow by induction.

Fix $n\geq 1$ and two irreducible local branches $A$ of $\Gamma_n$
at $(x,y)$ and $B$ of $\Gamma$ at $(y,z)$. We shall call $(A,B)$
a composable pair. Set $a=e_1(A)$ and $b=e_1(B)$. If $m_A = m_B = 1$ the composition of $A$
and $B$ produces a local cycle $\gamma_C = \sum_C q_C C$ at $(x,z)$ and the local degree of $\pi_1|_{\gamma_C}$ at $(x,z)$ is $ab$. Thus $\sum_C q_C e_1(C)=ab$ in this case. In general, if $A$ and $B$ carry branch multiplicities $m_A$ and $m_B$, we have $\sum_C  m_A m_B q_C e_1(C)=m_A m_B \,ab$. Since
$\sum_C q_C\geq 1$, we obtain
$$
\sum_C m_A m_B q_C\bigl(e_1(C)-1\bigr) = m_A m_B\Bigl(ab-\sum_C q_C\Bigr) \leq m_A m_B(ab-1).
$$

Summing over all
composable pairs, using the definition of $r_{1,n+1}$ and the above estimate, one gets
$$
r_{1,n+1}\leq \sum_{(A,B)} m_A m_B(ab-1).
$$
Write
$$
m_A m_B(ab-1)=m_A(a-1)\,m_B b+m_A\,m_B(b-1).
$$

For the first term, fix a branch $A$ at $(x,y)$. To sum over the
branches $B$ composable with $A$, we sum over the points $p\in\Gamma$
such that $\pi_1(p)=y$ and, at each such point, over the branches
$B\in\mathscr B_1(p)$. Since the first projection of $\Gamma$ has
degree $d$, we have
$$
\sum_{\substack{p\in\Gamma\\ \pi_1(p)=y}}
\ \sum_{B\in\mathscr B_1(p)} m_B e_1(B)=d.
$$
Thus, for this fixed $A$, summing $m_A(a-1)\,m_B b$ over all branches
$B$ composable with $A$ gives $d\,m_A(a-1)$.
Summing over all points of $\Gamma_n$ and all branches at each point
gives
$$
\sum_{(A,B)} m_A(a-1)\,m_B b
=d\sum_{p\in\Gamma_n}\ \sum_{A\in\mathscr B_n(p)} m_A(e_1(A)-1)
=d\,r_{1,n}.
$$

For the second term, fix a branch $B$ at $(y,z)$. We now sum over
the points $p\in\Gamma_n$ such that $\pi_2(p)=y$ and, at each such
point, over the branches $A\in\mathscr B_n(p)$. Since $e_2(A)\geq 1$
and the second projection of $\Gamma_n$ has degree $d^n$, we have
$$
\sum_{\substack{p\in\Gamma_n\\ \pi_2(p)=y}}
\ \sum_{A\in\mathscr B_n(p)} m_A
\leq
\sum_{\substack{p\in\Gamma_n\\ \pi_2(p)=y}}
\ \sum_{A\in\mathscr B_n(p)} m_A e_2(A)
=d^n.
$$
Thus, for this $B$, the sum of the second term is at most
$d^n m_B(e_1(B)-1)$. Summing over all points of $\Gamma$ and all
branches at each point gives
$$
\sum_{(A,B)} m_A\,m_B(b-1)
\leq d^n\sum_{p\in\Gamma}\ \sum_{B\in\mathscr B_1(p)} m_B(e_1(B)-1)
=d^n r_{1,1}.
$$

The two estimates give \eqref{eq:ramification-induction} and yield the desired result.
\end{proof}

\section{Geometric mean volume of iterated graphs}\label{sec:graphs}

Fix a Kähler form $\omega$ on $X$ with $\int_X\omega=1$ and equip $X$ with the  associated Hermitian metric. Let $\pi_1$ and $\pi_2$ be the projections of $X\times X$ onto its first and second factors, respectively, and put $\Omega:=\pi_1^*\omega+\pi_2^*\omega$. Then $\Omega$ defines a Hermitian metric on $X\times X$. 

\smallskip
Let $\alpha,\beta$ be two smooth semipositive real $(1,1)$-forms on a Riemann surface $Z$. Their \textit{geometric mean}, denoted by $\sqrt{\alpha\beta}$, is the unique continuous semipositive $(1,1)$-form on $Z$ satisfying $\alpha\otimes\beta =\sqrt{\alpha\beta}\otimes\sqrt{\alpha\beta}$. Writing $\alpha=g\omega_0$ and $\beta=h\omega_0$ for some fixed smooth strictly positive $(1,1)$-form $\omega_0$ and non-negative functions $g,h$, then $\sqrt{\alpha\beta}=\sqrt{gh}\,\omega_0$. This definition is independent of the choice of $\omega_0$, and the resulting form is smooth wherever both $\alpha$ and $\beta$ are strictly positive. Alternatively, this construction follows by considering sections of the canonical square root of the oriented real line bundle of real $(1,1)$-forms on $Z$,
defined by taking the positive square roots of its transition functions.

\smallskip

 Let $f$ be a holomorphic correspondence on $X$ with $d_1(f)=d_2(f)=d$. Recall that its graph is an algebraic cycle $\Gamma=\sum_j\Gamma_j$ where each $\Gamma_j$ is irreducible but not necessarily distinct. Denote by $\Gamma_n$ the graph of the $n^{th}$ iterate of $f$.  We define the  \emph{geometric mean volume }of $\Gamma_n$ as
$$\mathrm{GMV}(\Gamma_n):= \int_{\Gamma_n^{\mathrm{reg}}} \sqrt{ \omega_1 \omega_2 }, \quad \text{where} \quad \omega_i:=(\pi_i|_{\Gamma_n^{\mathrm{reg}}})^*\omega, \, i=1,2.$$

The main result of this section is the following control on the geometric mean volume. This can be used to estimate the number of isolated periodic points (\cref{prop:count}) and, more importantly the number of branches with small derivative (\cref{prop:branches}). Observe that the normalized ``arithmetic mean volume'' $d^{-n}\int_{\Gamma_n^{\mathrm{reg}}} \frac12 \big(\omega_1 + \omega_2 \big)$ is equal to $1$ for every $n$.  The normalized geometric mean volume, however, decreases exponentially fast.

\begin{proposition}\label{prop:I_n}
    Assume that $f$ is eventually non-weakly modular and let $I_n: = d^{-n} \mathrm{GMV}(\Gamma_n) $. Then, there are constants $C>0$ and $0<\rho<1$ such that $I_n\leq C\rho^n$ for every $n\geq1$.
\end{proposition}

The proof will follow from a contraction estimate for a suitable transfer operator associated with $f$. Let $\Gamma_j^{\mathrm{reg}}$ be the regular part for each $j$. For every $(x,y)\in\Gamma_j^{\mathrm{reg}}$ which is not a critical point of $\pi_1|_{\Gamma_j^{\mathrm{reg}}}$, define the \emph{slope function} by
\[
    s_f(x,y):=\sqrt{\frac{(\pi_2|_{\Gamma_j})^*\omega}{(\pi_1|_{\Gamma_j})^*\omega}(x,y)}.
\]

Notice that $s_f$ vanishes at points where the tangent space to $\Gamma_j$ is horizontal and takes the value $\infty$ where it is vertical. Moreover, $s_f=1$ at parabolic fixed points and, in particular, is identically equal to $1$ on the diagonal component of $\Gamma$. The slope function is related with the geometric mean between $\omega_1$ and $\omega_2$ by 
\begin{equation}\label{eq:gmv-sf}
    \sqrt{\omega_1\omega_2}=s_f\cdot\omega_1.
\end{equation}

The results of this section will show that, for non-weakly modular correspondences, as $n\to\infty$, the slopes $s_{f^n}$ concentrate near $0$ and $\infty$, allowing us to obtain an upper bound on the number of diagonal components of $\Gamma_n$. 

For a smooth function $u$ on $X$ and $x\in X \setminus B_1$, we can define
\[
    \mathcal L_f u(x):=\frac1d\sum_{y\in f(x) }s_f(x,y)u(y),
\]
where the sum is counted with multiplicity. Observe that $\mathcal L_f $ is a weighted version of the normalized pullback 
operator $d^{-1}f^*$ and, in view of the lemma below, it can be regarded as an analogue, for holomorphic 
correspondences, of the geometric transfer operator associated with 
the potential $-\log\|f'\|$ in the dynamics of rational maps.

\begin{lemma}\label{lem:sf-graph}
   Let $(x,y) \in \Gamma_j^{\mathrm{reg}}$ for some $j$. Let  $U \subset X$ be an open neighborhood of $x$ and  $\tau:U \to X$ be a holomorphic map such that, in a neighborhood of $(x,y)$, $\Gamma_j$ is given by the graph of $\tau$ over the first projection. Then,
\begin{equation}\label{eq:sf-slope}
    s_f(x,y)=\|D\tau(x)\|.
\end{equation}
    Here, $\| \cdot \|$ denotes the length of the vectors in $TX$ with respect to the Hermitian metric induced by $\omega$.
\end{lemma}

\begin{proof}
    Let $V$ be an open subset of $X$ such that $\tau(U)\subset V\subset X$. By shrinking $U$ and $V$ if necessary, one can assume that $U$ and $V$ are contained in coordinate charts with local coordinates  $z$ and $w$, respectively. We can choose such coordinates so that the point $x$ (resp. $y$) corresponds to $z=0$ (resp. $w=0$). Then,  $\omega=\varrho(z)\frac{i}{2}\d z\wedge\d \Bar{z}$ on $U$ and $\omega=\sigma(w)\frac{i}{2}\d w\wedge\d \Bar{w}$ on $V$ for some smooth positive functions $\varrho$ and $\sigma$. In a neighborhood of $0$, $\Gamma_j^{\mathrm{reg}}$ is parametrized by $(z,\tau(z))$ and $\tau(0)=0$ because $(x,y) \in \Gamma_j^{\mathrm{reg}}$. Therefore, 
    \begin{equation*} 
        s_f(0)=\sqrt{\frac{\tau^*(\sigma \d w\wedge\d \Bar{w})}{\varrho\d z\wedge\d \Bar{z}}(0)}=\sqrt{\frac{\sigma(0)}{\varrho(0)}}|\tau'(0)|.
    \end{equation*}
    On the other hand, for any $v\in T_xX$, we have $\|v\|=\sqrt{\varrho(0)}\,|\d z(v)|$,  and similarly for the $w$ coordinate. Then, 
    \[
        \|D\tau(0)(v)\|=\sqrt{\sigma(0)}\,|\d w(D\tau(0) \cdot v)|=\sqrt{\sigma(0)}\,|\tau'(0)\d z(v)| = s_f(0) \sqrt{\varrho(0)} |\d z(v)| = s_f(0) \|v\|.
    \]
    This implies \eqref{eq:sf-slope}.
\end{proof}

Now, let $x \in X \setminus B_1$.  Then $f$ admits $d$ local forward branches  $\tau_1,\ldots,\tau_d$ defined near $x$. The above lemma implies that
\begin{equation}\label{eq:Hf-slope}
    \mathcal L_f u(x)=\frac{1}{d}\sum_j\|D\tau_j(x)\|u(\tau_j(x)).
\end{equation}

\begin{lemma}\label{lem:Hf_contracting}
    The operator $\mathcal L_f $ defines a bounded linear operator on $L^2(X,\omega)$ with $\|\mathcal L_f \|\leq1$. If $f$ is not weakly modular, then $\|\mathcal L_f \|<1$.
\end{lemma}

\begin{proof}
    For the first assertion, it is enough to show that $\|\mathcal L_f u\|_2 \leq \|u\|_2$ for smooth $u$. Fix such $u$. By the Cauchy--Schwarz inequality and the fact that both projections of $\Gamma$ have degree $d$, we have
    \begin{align*}
        \|\mathcal L_f u\|_2^2 \leq\frac1d\int_X\sum_{y:(x,y)\in\Gamma}s_f(x,y)^2|u(y)|^2\,\omega(x)
        =\frac1d\int_\Gamma s_f^2|u\circ\pi_2|^2\,\pi_1^*\omega
        =\frac1d\int_\Gamma |u\circ\pi_2|^2\,\pi_2^*\omega=\|u\|_2^2,
    \end{align*}
which implies the first assertion.

    Suppose now that $\|\mathcal L_f \|=1$. We will show that in this case $f$ is weakly modular. Since $|\mathcal L_f u|\leq \mathcal L_f |u|$, there exist nonnegative functions $u_j$ with $\|u_j\|_2=1$ such that for $v_j:=\mathcal L_f u_j$, we have $\|v_j\|_2\to1$. Denote $b_j:=s_f\cdot (u_j\circ \pi_2)$ on $\Gamma$. Then $v_j=d^{-1}\sum_{a\in\Gamma\cap\pi_1^{-1}(x)} b_j(a)$. 
    
    Consider the sequences of measures $(v_j^2\omega)_{j \geq 1}$ and $(u_j^2\omega)_{j \geq 1}$ on $X$. After passing to a subsequence, we may assume $v_j^2\omega$ and $u_j^2\omega$ converge as $j\to\infty$ to probability measures $m_1$ and $m_2$ on $X$, respectively. Recall that $\pi_2^*\omega=s_f^2\pi_1^*\omega$, so that
$\pi_2^*(u_j^2\omega)=b_j^2\pi_1^*\omega$.
Denoting by $\|\cdot\|$ the total variation norm
of a signed measure, we obtain by the Cauchy--Schwarz inequality
    \begin{equation}\label{eq:c-s}
        \begin{aligned}
            \|(\pi_1|_\Gamma)^*(v_j^2\omega)-(\pi_2|_\Gamma)^*(u_j^2\omega)\|^2
            &=\left(\int_\Gamma|(v_j\circ\pi_1)^2-b_j^2|\ \pi_1^*\omega\right)^2\\
            &\leq \left(\int_\Gamma|b_j-v_j\circ\pi_1|^2\pi_1^*\omega\right)\left(\int_\Gamma|b_j+v_j\circ\pi_1|^2\pi_1^*\omega\right).
        \end{aligned}
    \end{equation}
    For the first term on the right hand side, notice that 
    \[
        \sum_{a\in\Gamma\cap\pi_1^{-1}(x)} |b_j(a)-v_j(x)|^2=\sum_{a\in\Gamma\cap\pi_1^{-1}(x)} b_j(a)^2-dv_j(x)^2.
    \]
    Integrating both sides over $X$ with respect to $\omega$, we obtain
    \[
        \int_\Gamma|b_j-v_j\circ\pi_1|^2\pi_1^*\omega=d(1-\|v_j\|_2^2)\to 0.
    \]
    For the second term, we have that
    \begin{align*}
        \int_\Gamma|b_j+v_j\circ\pi_1|^2\ \pi_1^*\omega
        &\lesssim \int_\Gamma b_j^2\ \pi_1^*\omega+\int_\Gamma (v_j\circ \pi_1)^2\ \pi_1^*\omega\\
        &=\int_\Gamma (u_j\circ \pi_2)^2\ \pi_2^*\omega+d\|v_j\|_2^2=d(1+\|v_j\|_2^2),
    \end{align*}
    which is bounded uniformly in $j$. By letting $j\to\infty$ in \eqref{eq:c-s}, we deduce that $(\pi_1|_\Gamma)^*m_1=(\pi_2|_\Gamma)^*m_2$, so $f$ is weakly modular. This proves the last assertion of the statement. 
\end{proof}

\begin{remark}
For correspondences induced by matrices in $\mathrm{SL}_2(\C)$ as in \cite{DKW21},
the slope function can be expressed in terms of the norm cocycle
and $\mathcal L_f$ is a standard perturbation of the Markov operator
along the real axis. In this setting, a similar operator and contraction estimate
appear in \cite{Goldsheid}.
\end{remark}

\begin{lemma}\label{lem:Hf_composition}
    Let $f$ and $g$ be two balanced holomorphic correspondences on $X$. Then $\mathcal L_{g\circ f}=\mathcal L_f \circ \mathcal L_g $. In particular, for every $n\geq1$, we have $\mathcal L_f ^n=\mathcal L_{f^n}$. 
\end{lemma}

\begin{proof}
Denote by $d_f$ and $d_g$, the degrees of $f$ and $g$ respectively.
    For $x \in X \setminus \big(B_1(f) \cup f^{-1}(B_1(g))\big)$, let $\tau_1,\ldots,\tau_{d_f}$ be the local forward branches of $f$ defined near $x$, counted with multiplicity, and for every $j$, let $y_j:=\tau_j(x)$ and let $\psi_{j,1},\ldots,\psi_{j,d_g}$ be the local forward branches of $g$ defined near $y_j$, again counted with multiplicity. By the definition of composition of correspondences, the maps $\psi_{j,\ell}\circ\tau_j$ give all local forward branches of $g\circ f$ near $x$ with multiplicities.

     By the chain rule, we have $\|D(\psi_{j,\ell}\circ\tau_j)(x)\|=\|D\psi_{j,\ell}(y_j)\|\cdot\|D\tau_j(x)\|$. Fix a smooth function $u$ on $X$. It follows from \eqref{eq:Hf-slope} that
    \begin{align*}
        \mathcal L_{g\circ f}u(x)
        &=\frac{1}{d_fd_g}\sum_{j=1}^{d_f}\sum_{\ell=1}^{d_g}\|D(\psi_{j,\ell}\circ\tau_j)(x)\|\,u(\psi_{j,\ell}(y_j))\\
        &=\frac{1}{d_f}\sum_{j=1}^{d_f}\|D\tau_j(x)\|\,(\mathcal L_g u)(y_j)=\mathcal L_f (\mathcal L_g u)(x).
    \end{align*}
    for $x$ outside $B_1(f) \cup f^{-1}(B_1(g))$. In particular $\mathcal L_{g\circ f}u = \mathcal L_f (\mathcal L_g  u)$ as functions in $L^2(X,\omega)$. The first assertion follows from the density of smooth functions in $L^2(X,\omega)$. The last assertion is immediate.
\end{proof}

In the following, for every $n\geq 1$, denote by $s_n:=s_{f^n}$. We will apply the above results to $\Gamma_n^{\mathrm{reg}}$. By definition and \eqref{eq:gmv-sf},
\begin{equation}\label{eq:In-Hf}
    I_n=d^{-n}\int_{\Gamma_n}\sqrt{\omega_1\omega_2}=d^{-n}\int_{\Gamma_n}s_n\,\omega_1=\int_X \mathcal L_{f^n}\mathbf1\,\omega=\int_X\mathcal L_f ^n\mathbf1\,\omega.
\end{equation}

\begin{proof}[Proof of \cref{prop:I_n}]
    Choose $k\geq1$ such that $f^k$ is non-weakly modular. By \cref{lem:Hf_contracting,lem:Hf_composition},
    \[
        q:=\|\mathcal L_f ^k\|=\|\mathcal L_{f^k}\|<1.
    \]
    Choose $0<\rho<1$ such that $q\leq\rho^k$. We can write $n=km+r$ for some $0\leq r<k$. Again by \cref{lem:Hf_contracting}, we obtain
    \[
        \|\mathcal L_f ^n\|\leq q^m\|\mathcal L_f \|^r\leq\rho^{km}\leq\rho^{-(k-1)}\rho^n.
    \]
    The desired result follows from \eqref{eq:In-Hf} by taking $C=\rho^{-(k-1)}$.
\end{proof}

\begin{remark}
By Wirtinger's theorem, the volume form on $\Gamma_n^{\mathrm{reg}}$, denoted by $\vol_n$, is just $\Omega|_{\Gamma_n^{\mathrm{reg}}}$. Away from the critical points of $\pi_1|_{\Gamma_n^{\mathrm{reg}}}$, we have $\mathrm{vol}_n=(1+s_n^2)\omega_1$. Therefore,
\[
    I_n=d^{-n}\int_{\Gamma_n}\frac{s_n}{1+s_n^2}\,\mathrm{vol}_n,
\]

For $0<\varepsilon<1$, set
\[
    E_n(\varepsilon):=\{a\in\Gamma_n^{\mathrm{reg}}:\varepsilon\leq s_n(a)\leq\varepsilon^{-1}\}.
\]
This is the part of the graph whose tangent lines are neither close to horizontal nor close to vertical. On this set,
\[
    \frac{s_n}{1+s_n^2}=\frac1{s_n+s_n^{-1}}\geq\frac1{\varepsilon+\varepsilon^{-1}}.
\]
Consequently, if $f$ is eventually non-weakly modular, then
\[
    d^{-n}\vol(E_n(\varepsilon))\leq(\varepsilon+\varepsilon^{-1})I_n\leq C(\varepsilon+\varepsilon^{-1})\rho^n.
\]
In particular, choosing $\varepsilon_n=\kappa^n$ with $\rho<\kappa<1$ gives
\[
    d^{-n}\mathrm{vol}_n(E_n(\varepsilon_n))\leq2C(\rho/\kappa)^n.
\]
Thus, outside a set of exponentially small normalized area, the tangent lines are exponentially close to the horizontal or vertical directions. Related results have been proven in \cite{Luo25PAMS}.
\end{remark}

The first application of \cref{prop:I_n} is an estimate on the number of isolated periodic points for eventually non-weakly modular correspondences. Recall that one can decompose the algebraic cycle associated with $\Gamma_n$ as 
$[\Gamma_n] = c_n [\Delta] + \Gamma_n'$,
where $c_n \geq 0$ and every component of $\Gamma_n'$ intersects $\Delta$ the at points corresponding to $\mathbf P_n$. We keep the convention that every point is counted with multiplicity as explained in \cref{subsec:multipliers}.

\begin{proposition}\label{prop:count}
    Let $f$ be an eventually non-weakly modular correspondence and let $0<\rho<1$ be as in  \cref{prop:I_n}. Then, the coefficient $c_n$ satisfies $c_n=O(d^n\rho^n)$. Moreover,
    \[
        \#\mathbf P_n=2d^n+O(d^n\rho^n)
    \]
    counted with multiplicity.
\end{proposition}

\begin{proof}
Notice that $\mathrm{GMV}(\Gamma_n) = c_n \mathrm{GMV}(\Delta) + \mathrm{GMV}(\Gamma'_n)$. On $\Delta$, we have that $s_n=1$ and $\mathrm{GMV}(\Delta)=\int_\Delta\pi_1^*\omega=\int_X\omega=1$, so $\mathrm{GMV}(\Gamma_n) = c_n  + \mathrm{GMV}(\Gamma'_n)$. Therefore, by \cref{prop:I_n},
\[
    c_n\leq \mathrm{GMV}(\Gamma_n)=d^nI_n\leq Cd^n\rho^n.
\]
Recall that the degrees on $H^0$ and $H^2$ are both $d^n$. By the Lefschetz fixed-point formula for correspondences (see \cite[Proposition 1.3.6]{Kleiman1968}), we have
$$
    [\Gamma_n]\cdot[\Delta]=2d^n-\operatorname{Tr}\big((f^n)^*|_{H^1(X,\mathbb C)}\big).
$$

To estimate the above trace, let $\{\xi_1,\ldots,\xi_g\}$ be an
orthonormal basis of $H^{1,0}(X)$ with respect to the Hermitian
inner product in \eqref{eq:L2norm}. Since $X$ is compact, there exists a constant $C>0$ such that $i\xi_j\wedge\overline{\xi_j}\leq C\omega$ for every $j$. Consequently, on $\Gamma_n^{\mathrm{reg}}$, we have
\[
    \left|i\pi_2^*\xi_j\wedge\pi_1^*\overline{\xi_j}\right|
    \leq C\sqrt{\omega_1\omega_2}.
\]
It follows from \cref{prop:I_n} that
\begin{align*}
    \left|\left\langle(f^n)^*\xi_j,\xi_j\right\rangle\right|
    =\left|\int_{\Gamma_n}
    i\pi_2^*\xi_j\wedge\pi_1^*\overline{\xi_j}\right|
    \leq C\int_{\Gamma_n}\sqrt{\omega_1\omega_2}
    =C\,\mathrm{GMV}(\Gamma_n)
    =O(d^n\rho^n).
\end{align*}
Summing over $j$, we obtain
\[
    \left|\operatorname{Tr}
    \big((f^n)^*|_{H^{1,0}(X)}\big)\right|
    =O(d^n\rho^n).
\]
By complex conjugation, the same estimate holds on
$H^{0,1}(X)$. Hence, by the Hodge decomposition, we have
\[
    \operatorname{Tr}\big((f^n)^*|_{H^1(X,\mathbb C)}\big)
    =O(d^n\rho^n).
\]

As a result, we have
\[
    \# \mathbf P_n=[\Gamma_n']\cdot[\Delta]
    =[\Gamma_n]\cdot[\Delta]-c_n[\Delta]^2
    =2d^n+O(d^n\rho^n).\qedhere
\]
\end{proof}

\bigskip

\begin{remark}\label{rmk:diagonal-multiplicity}
Observe that if $c_n\neq 0$, every point $x\in X$ is periodic
of order $n$, being fixed by the identity branch of $f^n$.
In particular, every point of $B_1\cup B_2$ is periodic.
Consequently, if $f$ is critically aperiodic and
$B_1\cup B_2\neq\varnothing$, then $c_n=0$ for every $n\geq 1$.
Thus, in this case, the above estimate on $c_n$ is not needed
in the proof of \cref{thm:main}.

On the other hand, it may happen that
$B_1\cup B_2=\varnothing$, for instance when $f$ is the
correspondence associated with a finitely generated group
of automorphisms, as in \cite{DKW21}. In this case, $f$ is
trivially critically aperiodic, but one may still have
$c_n\neq 0$ for certain values of $n$. Indeed, $c_n$ is precisely the number of words of length $n$
in the chosen generators whose product is the identity.
The above proposition implies that the proportion of
such words is exponentially
small.
\end{remark}

\section{Good branches}\label{sec:branches}

In this section we introduce the appropriate notion of good branches adapted to our settings. By symmetry, one defines only good forward branches. Good backward branches are defined by applying the definition to $f^{-1}$.

As in the previous section we fix a Kähler form $\omega$ on $X$. We will also denote by $\omega$ the associated hermitian metric.
Fix a finite holomorphic atlas $\mathcal U=\{U_j\}_{j=1}^M$ on $X$. Denote by $\omega_j$ the metric on $U_j$ induced by the standard euclidean metric on each chart. One can choose $\mathcal U$ so that $\frac34\omega_j \leq \omega|_{U_j} \leq \frac43 \omega_j $ for every $j=1,\ldots,M$.

For a fixed small constant $r>0$ which will be determined later, choose a maximal $r$-separated set $\{p_1,\ldots,p_s\}$ in $X$. This means $\dist (p_i,p_j)\geq r$ for any pair $(i,j)$ with $i\neq j$, and the  metric balls $\{\B(p_i,r)\}_{i}$ cover $X$. For each $i$ choose concentric coordinate disks $$D_i\Subset D_i'\Subset D_i''$$ centered at $p_i$, with radii $5r$, $15r$, and $cr$, respectively, where $c >0$ is a constant chosen as in the lemma below. Its proof is elementary and follows from the fact that the union of all the $B_{1,n} \cup B_{2,n}$ is a countable set. We omit the dependence of $D_i,D_i'$ and $D_i''$ on $r$ to lighten the notation. By our choice of the atlas, we have $\B(p_i,3r)\Subset D_i$.

\begin{lemma}
Denote by $B_{j,n}$ the critical values of $\pi_j|_{\Gamma_n}$, $j=1,2$. There exists $c\in (50,51)$ such that, for every $i$ and every $n \geq 1$, $\partial D_i''$ is disjoint from $B_{1,n} \cup B_{2,n}$. 
\end{lemma}

\begin{lemma} \label{lemma:bounded-overlap}
    Every point of $X$ is contained in at most $N$ of the $D_i''$'s for some constant $N>0$ independent of $r$ and the choice of $p_i$'s.
\end{lemma}
\begin{proof}
    From the compactness of $X$, there exist constants $c_1>c_2>0$ such that for any $x\in X$ and all sufficiently small $r>0$, we have $
        c_2r^2\leq \Area(\B(x,r))\leq c_1r^2$. 
        
        Fix $x\in X$. For any $i$ in the set $\cS:=\{i: x\in D_i''\}$, we have $\B(p_i,r/2)\subset \B(x,100r)$ and the disks $\{\B(p_i,r/2)\}_{i\in\cS}$ are disjoint from each other. It follows that $\sum_{i\in\cS}\Area(\B(p_i,r/2))\leq\Area(\B(x,100r))$. Using the above fact, we deduce that $\#\cS\cdot c_2\frac{r^2}{4}\leq 10^4c_1 r^2$. Therefore, $\#\cS\leq 40^4c_1/c_2$, which is independent of $x$, $r$, and the choice of $p_i$.
\end{proof}

We will need the following standard lemma relating diameter and area. See \cite{dinh-sibony:cime} or \cite{Briend-Duval01}. The proof can be easily adapted to our case. We denote by $\D_r$ the open disk in $\C$ of radius $r$ and centered at the origin.

\begin{lemma}\label{lem:small-image}
There exist $E_0>0$ and $C>0$, depending only on the metric of $X$, such that
every non-constant holomorphic map $h\colon \D_2\to X$ with area
$E=\int_{\D_2}h^*\omega\leq E_0$ satisfies $\operatorname{diam} h(\D_1)\leq C\sqrt E$.

\end{lemma}

We consider forward branches over $D_i''$ for each $i$. Since $\pi_1|_{\Gamma_n}$ has no critical value on $\partial D_i''$, it is a ramified covering over $D_i''$ of degree $d^n$. A \textit{forward branch} over $D_i''$ for $f^n$ is a holomorphic map $\tau: D_i''\to X$ such that the graph $\{(x,\tau(x)): x \in D_i''\}$ is contained in $\Gamma_n$. Let $0<\rho<1$ be as in \cref{prop:I_n} and fix $0<\gamma<-\log\rho$.

\begin{definition} \label{def:good-branch}
    In the above notation, we say that a holomorphic map $ \tau: D_i''\to X$  is a \textit{good (forward) branch} of $\Gamma_n$ over $D_i''$ if the graph of $\tau$ is contained in $\Gamma_n$ and the following conditions are satisfied:
\[
   \Area(\tau(D_i''))\leq E \qquad \text{and} \qquad \sup_{D_i}\|D\tau\|\leq e^{-\gamma n}.
\]
By abuse of notation, we will also call $V=\text{graph}\big(\tau: D_i''\to X\big) \subset \Gamma_n$ a good branch. Here area is counted with multiplicity, i.e.,
$\Area(\tau(D_i''))=\int_{D_i''}\tau^*\omega$.
\end{definition}

We fix $0<E<E_0$, where $E_0$ is as in \cref{lem:small-image}. By taking $E$ smaller if necessary, we may assume that
$C\sqrt{E}$ is smaller than the Lebesgue number of the atlas.
Hence, by \cref{lem:small-image}, for every branch
satisfying the area condition above, the image $\tau(D_i')$
is contained in a coordinate chart.

\begin{proposition}\label{prop:branches} For $i=1,\ldots,s$ and $n \geq 1$, let $\mathbf B_{n,i}$ denote the number of points in
$\pi_1^{-1}(p_i)\cap\Gamma_n$ lying on components over $D_i''$ that are
not good forward branches of $f^n$. We count each component separately,
with its cycle coefficient and the local multiplicities of $\pi_1$.
Then there exist constants $A>0$ and $r_0>0$ such that for all $n\geq 1$ and $0<r<r_0$, the following holds:
\[
     d^{-n}\sum_{i=1}^s\mathbf B_{n,i} \leq A\big((n+1)+r^{-2}(e^{\gamma}\rho)^n\big).
\]
\end{proposition}

\begin{proof}
Fix $i=1,\ldots,s$ and $n \geq 1$. Let $V$ be one of the irreducible components of $\pi_1^{-1}(D_i'')\cap\Gamma_n$. Then $\pi_1:V\to D_i''$ is a ramified covering of degree $e_V$. If $V$ is not a good branch, we are in one of the following three cases:

\begin{enumerate}
    \item $e_V>1$;
    \item $V$ is the graph of some $\tau: D_i''\to X$, with $\Area(\tau(D_i'')) >E$;
    \item $V$ is the graph of some $\tau: D_i''\to X$ with  $\Area(\tau(D_i''))\leq E$, but $\sup_{D_i}\|D\tau\|> e^{-\gamma n}$.
\end{enumerate}
In what follows, each component $V$ is counted with its cycle coefficient. Set
\begin{align*}
    \mathbf B_{n,i}^{(1)}:=\sum_{V:\,e_V>1} e_V, \quad
    \mathbf B_{n,i}^{(2)}:=\#\{V:V \text{ satisfies (2)}\}, \quad
    \mathbf B_{n,i}^{(3)}:=\#\{V:V \text{ satisfies (3)}\},
\end{align*}
so that $ \mathbf B_{n,i}=\mathbf B_{n,i}^{(1)}+\mathbf B_{n,i}^{(2)}+\mathbf B_{n,i}^{(3)}$. We will bound each of these three terms separately.

\smallskip
We begin by estimating the sum of the terms $\mathbf B_{n,i}^{(1)}$. If $e_V>1$, then $V$ cannot be a graph over $D_i''$ and all points in $\pi_1^{-1}(p_i)\cap V$ are counted in $\mathbf B_{n,i}$. Consider the normalization $\widetilde{V}$ of $V$. It induces a holomorphic map $\widetilde{\pi}_1:\widetilde{V}\to D_i''$ of degree $e_V$.
Since $\partial D_i''$ contains no critical values of $\widetilde{\pi}_1$,
we may apply the Riemann--Hurwitz formula to obtain
\[
  \chi(\widetilde{V})
  = e_V \cdot\chi(D_i'') - \sum_{q\in\widetilde{V}} (r_q-1),
\]
where $r_q$ denotes the ramification index of $\widetilde{\pi}_1$ at $q$.
As $D_i''$ is biholomorphic to an open disk, we have $\chi(D_i'')=1$.
Hence,
\[
  \chi(\widetilde{V})=e_V-r_V, \quad \text{where} \quad
  r_V:=\sum_{a\in V}
  \sum_{(B,a)\in\operatorname{Irr}(V,a)}
  \big(e_1(B,a)-1\big)
\]
is the number of ramification points of $\widetilde{\pi}_1$
in $\widetilde{V}$, counted with multiplicity. Here, $e_1(B,a)$ is the local intersection multiplicity of $B$ with the fiber of $\pi_1$ through $a$.

By the definition of normalization, each point $\widetilde a\in\widetilde V$
corresponds to a local irreducible germ $(B,a)$ of $V$ at $a$,
and $\deg_{\widetilde a}\widetilde{\pi}_1=e_1(B,a)$.  Let $b\geq 1$ be the number of connected components of $\partial\widetilde{V}$. Then $\chi(\widetilde{V})=2-2g(\widetilde{V})-b\leq 1$. Hence, we have $r_V\geq e_V-1\geq 1$, so $e_V\leq r_V+1 \leq 2r_V$. It follows that
\[
    \sum_{i=1}^s\mathbf B_{n,i}^{(1)}\leq 2\sum_i\sum_{V:\,e_V>1} r_V\leq 2N r_{1,n},
\]
where $r_{1,n}$ is as in \cref{def:ramification-numbers}. For the last inequality, we have used the fact that every point of $X$ is contained in at most $N$ of the $D_i''$'s. Using \cref{lem:endpoint-ramification}, we get that $d^{-n}\sum_{i=1}^s\mathbf B_{n,i}^{(1)}\leq Cn$.

\smallskip
To estimate the sum of the terms $\mathbf B_{n,i}^{(2)}$,
we first note that, by \cref{lemma:bounded-overlap}, the components $V$ satisfying (2)
cover a subset of $\Gamma_n$ with at most $N$ overlaps away from the singular locus, before accounting for cycle coefficients.
Since $E<\Area(\tau(D_i''))=\int_V\pi_2^*\omega$
for each such component, it follows that
\[
    E\sum_{i=1}^s\mathbf B_{n,i}^{(2)}
    \leq \sum_i\sum_{V\text{ in Case (2)}}\int_V\pi_2^*\omega
    \leq N\int_{\Gamma_n}\pi_2^*\omega
    = Nd^n.
\]
Consequently,
$d^{-n}\sum_{i=1}^s\mathbf B_{n,i}^{(2)}\leq N/E$.
\smallskip

We now estimate the sum of the terms $\mathbf B_{n,i}^{(3)}$. Fix $V=\text{graph}\big(\tau: D_i''\to X\big) \subset \Gamma_n$ for some $\tau: D_i''\to X$ with  $\Area(\tau(D_i''))\leq E$  and $\sup_{D_i}\|D\tau\|> e^{-\gamma n}$. By construction, for any $x\in D_i$, we have
$\B(x,5r)\Subset D_i'$, and $D_i'$ is contained in a
coordinate chart. Moreover, by \cref{lem:small-image}
and our choice of $E$, the image $\tau(D_i')$ is
also contained in a coordinate chart.

Working in these local coordinates on the source and the target,
we obtain, by the mean value inequality and the fact that the
Euclidean metric and $\omega$ are uniformly comparable on each chart,
\[
    \sup_{D_i}\|D\tau\|
    \leq k r^{-2}\int_{D_i'}\|D\tau\|\,\omega,
\]
for some constant $k>0$ independent of $r$ and $i$.

On the other hand, since $V$ is the graph of $\tau$, combining \eqref{eq:gmv-sf} and \eqref{eq:sf-slope}, yields
\[
    \int_{D_i'}\|D\tau\|\,\omega= \int_{V\cap\pi_1^{-1}(D_i')} s_{f^n}  \cdot \pi_1^*\omega = \int_{V\cap\pi_1^{-1}(D_i')}\sqrt{\omega_1\omega_2}=\mathrm{GMV}\big(V \cap \pi_1^{-1}(D_i')\big) .
\]
Therefore, for those $V$ in Case (3), we have the estimate
\[
\begin{aligned}
   k^{-1}r^2e^{-\gamma n}\sum_i\mathbf B_{n,i}^{(3)}&\leq \sum_i\sum_{V\text{ in Case (3)}} \mathrm{GMV}\big(V \cap \pi_1^{-1}(D_i')\big)\\
   &\leq N\cdot\mathrm{GMV}(\Gamma_n) \leq CNd^n\rho^n,
\end{aligned}
\]
where the last inequality follows from \cref{prop:I_n}.
Consequently,  $d^{-n}\sum_{i=1}^s\mathbf B_{n,i}^{(3)}
    \leq C'r^{-2}(e^\gamma\rho)^n$, for some constant $C' >0$. Combining the estimates for the three cases finishes
the proof of the proposition.
\end{proof}

In particular,  under the assumptions of \cref{prop:branches}, for any real numbers $\mu_1,\ldots,\mu_s\in[0,1]$, one has
\begin{equation} \label{eq:bad-branches-mass}
   d^{-n}\sum_{i=1}^s \mu_i\mathbf B_{n,i}
 \leq A\big((n+1)\max_{1\leq i\leq s}\mu_i
             +r^{-2}(e^\gamma\rho)^n\big).  
\end{equation}

\section{Equidistribution of periodic points}

In this section we prove \cref{thm:main}. The proof builds on some of the ideas introduced in the recent work of de Thélin, Dinh and the first-named author \cite{DDK25}. We will only prove \eqref{eq:main}, since \eqref{eq:main2} is obtained by the same argument applied to $f^{-1}$ instead of $f$. In order to simplify the notation, we denote $\mu=\mu^-$. The main idea is to consider a partition of $X$ by cells $\W_i$ of exponentially small diameter.  We write $$f^n=f^{n-k}\circ f^k,$$ where $k=\lfloor n/2\rfloor$.
For each pair of cells $\W_i,\W_j$, we pair good forward branches of
$f^k$ mapping $\W_i$ into $\W_j$ with good forward branches of $f^{n-k}$
mapping $\W_j$ into $\W_i$. The contraction estimates for each branch will yield a fixed point of the composition in $\W_i$.

\medskip

Let $0<\rho<1$ be the constant in \cref{prop:I_n} and put $\chi=-\log\rho$. Fix $0<\gamma<\gamma'<\chi$, and write
$k=\lfloor n/2\rfloor$. As mentioned above, we will only prove the equidistribution of forward (attracting) branches towards $\mu^-$. 

Let $0<r<r_0$. We take a smaller $r_0$ if necessary so that
balls of radius $3r$ are geodesically convex. We shall choose $r$ as a
function of $n$ later. Take the points $p_1,\ldots,p_s$ and the disks
$D_i\Subset D_i'\Subset D_i''$ as in \cref{sec:branches}.
Since the balls $\B(p_i,r/2)$ are pairwise disjoint, we have that $s\lesssim r^{-2}$.

For $R\in[2r,3r]$, put
\[
 S_R:=\bigcup_{i=1}^s\{x\in X:|\dist(x,p_i)-R|\leq 3r^2\}.
\]
By Fubini's theorem and \cref{lemma:bounded-overlap}, we have
\[
 \int_{2r}^{3r}\mu(S_R)\,dR
 \leq 6r^2\sum_i \mu(\B(p_i,4r))
 \leq Cr^2.
\]
Hence, there exists $R\in[2r,3r]$ such that
$\mu(S_R)\leq Cr$. We fix such $R$ from now on.

For each $i=1,\ldots,s$, we define the cell $\W_i$ and its \emph{core} by
\[
 \W_i:=\B(p_i,R)\setminus\bigcup_{\ell<i}\B(p_\ell,R)  \quad \text{and} \quad \W_i^\core:=\{x\in X:\dist(x,X\setminus\W_i)>r^2\}.
\]

Notice that the $\W_i$ form a partition of $X$ and have
diameter at most $6r$. Observe also that $\W_i\subseteq\B(p_i,3r)\Subset D_i \Subset D_i''$ for every $i$,
although the center $p_i$ does not necessarily belong to $\W_i$.

It is easy to construct smooth functions $v_i$ satisfying
\[
  0\leq v_i\leq\mathbf 1_{\W_i^\core},\qquad
  v_i=1\ \text{on } \W_i\setminus S_R,\qquad
  \|v_i\|_{\mathscr C^1}\leq Cr^{-2},
\]
where $C>0$ is independent of $i$ and $r$.  In particular, since $\mu(S_R)\leq Cr$,
\begin{equation}\label{eq:coreloss}
 \sum_{i=1}^s \big(\mu(\W_i)- \langle \mu,v_i
 \rangle \big)\leq Cr.
\end{equation}

\subsection{Transitions between cells}

Let $\rho, \chi,\gamma$ and $\gamma'$ be as above. Choose $\alpha>0$ sufficiently small that
\[
 \alpha<\gamma'/2,\qquad 4 \alpha< -\tfrac12\log\lambda,\qquad
 2\alpha<\tfrac12(-\log\rho-\gamma').
\]
Set $$r=e^{-\alpha n}.$$
Most of our estimates will hold for $r$ independent or $n$, but later in the proof we will need that $r$ decreases exponentially with $n$ as above.

Recall that $k=\lfloor n/2\rfloor$. For $\ell \in\{k,n-k\}$ and sufficiently large $n$, we have
$3r e^{-\gamma' \ell}<r^2$. Applying \cref{prop:branches} with $\ell$ instead of $n$ and  $\gamma'$ instead of
$\gamma$ gives that  every good forward branch
$\tau:D_i''\to X$ of $f^\ell$ satisfies
$\sup_{D_i}\|D\tau\|\leq e^{-\gamma' \ell}$. We recall that we count all branches
with their multiplicities.

Put $\mu_i=\mu(\W_i)$. Since $\W_i\subset\B(p_i,3r)$, we have
$\mu_i\leq\Omega(3r)$, where $\Omega$ is the measure regularity function from
\cref{def:measure-regularity}. Applying \eqref{eq:bad-branches-mass} gives
\begin{equation}\label{eq:discarded-rows}
 d^{-\ell}\sum_{i=1}^s\mu_i\mathbf B_{\ell,i}
 \leq C(\ell+1)\Omega(3r)+Cr^{-2}(e^{\gamma'}\rho)^\ell.
\end{equation}

For $1\leq i,j\leq  s$, set
$$A_{ij}^\ell:= \big\{ \text{good branches } \tau: D_i''\to X \text{ of } f^\ell  : \tau(p_i)\in \W_j^\core \big\} \quad \text{and}\quad a_{ij}^\ell:= d^{-\ell} \cdot \# A_{ij}^\ell.$$

The lemma below shows that pairing branches in the above families produces periodic points of $f^n$ together with a control on their multiplier.

\begin{lemma}\label{lem:branch-pairing}
For all sufficiently large $n$
and every pair of branches $\tau_{ij}^k\in A_{ij}^k$ and
$\tau_{ji}^{n-k}\in A_{ji}^{n-k}$, the composition
$h_n:=\tau_{ji}^{n-k}\circ\tau_{ij}^k$ is a local branch of $f^n$
with a unique fixed point $x\in \W_i$. Moreover,
\[
 |h_n'(x)|\leq e^{-\gamma'n}\leq e^{-\gamma n}.
\]
\end{lemma}

\begin{proof}
Recall that $3re^{-\gamma'\ell}<r^2$ for  $\ell\in\{k,n-k\}$.
Let $\tau\in A_{ij}^\ell$. Since $\tau$ is a good branch,
we have $\sup_{D_i}\|D\tau\|\leq e^{-\gamma'\ell}$
(see \cref{def:good-branch}). By the mean value inequality
and the geodesic convexity of $\B(p_i,3r)$, we obtain
\[
 \dist(\tau(x),\tau(p_i))\leq 3re^{-\gamma'\ell}<r^2
 \qquad\text{for every }x\in\overline{\B(p_i,3r)}.
\]
Since $\tau(p_i)\in \W_j^\core$, it follows that
\[
 \tau(\overline{\B(p_i,3r)})\subset \W_j\subset\B(p_j,3r).
\]

Applying this observation to both $\tau_{ij}^k$ and
$\tau_{ji}^{n-k}$, we deduce that $h_n$ maps
$\overline{\B(p_i,3r)}$ into $\W_i$. Moreover, by the derivative
bounds on the two branches, $h_n$ is Lipschitz on
$\overline{\B(p_i,3r)}$ with Lipschitz constant at most
$e^{-\gamma'n}<1$. Hence,
$h_n$ admits a unique fixed point $x\in \W_i$. Clearly,
$|h_n'(x)|\leq e^{-\gamma'n}\leq e^{-\gamma n}$.
\end{proof}

We now show that the branches in \(A_{ij}^\ell\) are abundant in a sense that we make precise below. Consequently, it will suffice to consider these branches in the proof of our main theorem.

\begin{definition} \label{def:deficit}
For $\ell\in\{k,n-k\}$, we define
\[
 \Delta_\ell:=\sum_i\mu_i\sum_j(\mu_j-a_{ij}^\ell)_+,
\]
where, for $t \in \mathbb R$, we denote $t_+:=\max\{t,0\}$.
\end{definition}

The quantity $\Delta_\ell$ measures the average defect in the
 number of good branches with sufficient contraction rate between cells. The lemma below should be compared with the
estimate obtained in the proof of \cite[Proposition~5.2]{DDK25}.
Here, we use this estimate directly, without introducing the
notions of nice and safe cells present in the aforementioned work.

\begin{lemma} \label{lemma:rowdeficit}
    In the above notation, we have that $$\Delta_\ell \leq C\bigl[r+r^{-4}\lambda^\ell+(\ell+1)\Omega(3r)
                    +r^{-2}(e^{\gamma'}\rho)^\ell\bigr],$$
    for some constant $C>0$ independent of $n,\ell$ and $r$.
\end{lemma}
\begin{proof}
    We will apply the equidistribution of images towards $\mu^- = \mu$.  Let $E_{\ell,i}$ be the set obtained from $f^\ell(p_i)$ by removing
the images of $p_i$ under all good forward branches of $f^l$
over $D_i''$, taking multiplicities into account.
Thus, $\#E_{\ell,i}=\mathbf B_{\ell,i}$.
Since $v_j\leq\mathbf 1_{\W_j^\core}$, we have
\[
 d^{-\ell}\sum_{y\in f^\ell(p_i)}v_j(y)
 \leq a_{ij}^\ell+d^{-\ell}\sum_{y\in E_{\ell,i}}v_j(y).
\]
Applying \cref{prop:equidistribution} to $v_j$, we obtain
\[
 a_{ij}^\ell\geq \langle\mu,v_j\rangle-Cr^{-2}\lambda^\ell
       -d^{-\ell}\sum_{y\in E_{\ell,i}}v_j(y).
\]
where we have used that
$\|v_j\|_{\mathscr C^1}\leq Cr^{-2}$ and $v_j\leq\mathbf 1_{\W_j^\core}$. Since $0\leq v_j\leq\mathbf 1_{\W_j}$ and the $\W_j$ form a
partition of $X$, we have $\sum_j v_j\leq 1$. Hence,
\[
 \sum_j\sum_{y\in E_{\ell,i}}v_j(y)
 =\sum_{y\in E_{\ell,i}}\sum_j v_j(y)
 \leq \#E_{\ell,i}=\mathbf B_{\ell,i}.
\]
It follows from the above estimates that, 
\begin{align}
 \Delta_\ell &=\sum_i\mu_i\sum_j(\mu_j-a_{ij}^\ell)_+ \notag\\
 &\leq \sum_j\big(\mu_j-\langle\mu,v_j\rangle\big)
       +C_1 sr^{-2}\lambda^\ell
       +d^{-\ell}\sum_i\mu_i\mathbf B_{\ell,i} \notag\\
 &\leq C\bigl[r+r^{-4}\lambda^\ell+(\ell+1)\Omega(3r)
                    +r^{-2}(e^{\gamma'}\rho)^\ell\bigr],
\end{align}
for some constant $C>0$ where in the last inequality we have used \eqref{eq:coreloss},
\eqref{eq:discarded-rows} and the fact that $s\lesssim r^{-2}$. This gives the desired estimate.
\end{proof}

\subsection{Counting periodic points}

We now count the attracting periodic points obtained by composing
pairs of branches as in \cref{lem:branch-pairing}. For each
$i=1,\ldots,s$, put
\[
 s_i^-:=d^{-n}\#\{(x,B)\in\widetilde{\mathbf A}_{n,\gamma}:
 x\in \W_i\},
\]
where the elements of $\widetilde{\mathbf A}_{n,\gamma}$ are
counted with multiplicity as in \cref{subsec:multipliers}.

 Recall that,
for each $j$, the number of pairs of branches in
$A_{ij}^k\times A_{ji}^{n-k}$ is $d^n a_{ij}^k a_{ji}^{n-k}$,
counted with multiplicity. Since each such pair gives rise to
an attracting periodic point in $\W_i$, we would like to use
the sum of these quantities over $j$ as a lower bound for
$d^n s_i^-$. Some care is needed, however, since different pairs of branches
may give rise to the same periodic point, or even to the same
local branch of $f^n$ at that point. The key observation is that
these different factorizations contribute to the multiplicity
of the corresponding branch in $\Gamma_n$, which is already
taken into account in our convention for counting periodic
points (see \cref{subsec:multipliers}).
\begin{lemma}\label{lem:counting-pairs}
For every $i=1,\ldots,s$ and all sufficiently large $n$, we have
\[
 s_i^-\geq\sum_j a_{ij}^k a_{ji}^{n-k}.
\]
\end{lemma}
\begin{proof}
Fix $i$ and consider a pair of branches
$\tau_{ij}^k\in A_{ij}^k$ and
$\tau_{ji}^{n-k}\in A_{ji}^{n-k}$ for some $j$.
By \cref{lem:branch-pairing}, their composition
$h_n:=\tau_{ji}^{n-k}\circ\tau_{ij}^k$ admits a unique
fixed point $x\in\W_i$. Denoting by $B$ the germ of the
graph of $h_n$ at $(x,x)$, we have
$(x,B)\in\widetilde{\mathbf A}_{n,\gamma}$.

Consider now all the pairs of branches giving rise to the
same $(x,B)$. We claim that their number, counted with
multiplicity, is bounded by the multiplicity of $B$ in
$\Gamma_n$. Indeed, distinct factorizations of $h_n$ give rise to
distinct intermediate points $\tau_{ij}^k(z)$ for a generic
point $z$ sufficiently close to $x$. Otherwise, two first
branches would coincide as germs at $x$. Since the cells
form a partition, their common value at $x$ determines $j$
uniquely. The identity principle then implies that the
first branches coincide on $D_i''$, and, since they are
nonconstant, that the second branches coincide on $D_j''$
as well.

By the definition of composition of correspondences, each
such factorization contributes the product of the
multiplicities of its two branches to the multiplicity of
$h_n(z)$ in $f^n(z)$. For generic $z$ close to $x$, the
latter is precisely the multiplicity of $B$ in $\Gamma_n$.
This proves the claim.

Summing over all distinct pairs
$(x,B)\in\widetilde{\mathbf A}_{n,\gamma}$ with $x\in\W_i$,
taking into account the cycle multiplicity of each branch $B$,
we obtain
\[
 d^n s_i^-\geq\sum_j\#A_{ij}^k\,\#A_{ji}^{n-k}
 =d^n\sum_j a_{ij}^k a_{ji}^{n-k},
\]
as desired.
\end{proof}

The next step is to show that the lower bound in
\cref{lem:counting-pairs} is approximately $\mu_i$ in a quantitative way. In view of the
equidistribution of images towards $\mu=\mu^-$, we expect that
$a_{ij}^k$ and $a_{ji}^{n-k}$ are approximately equal to
$\mu_j$ and $\mu_i$, respectively, since $n$ is large. Thus, we expect
\[
 \sum_j a_{ij}^k a_{ji}^{n-k}
 \simeq \sum_j\mu_j\mu_i=\mu_i.
\]
for $n$ large. As in \cite{DDK25}, this is hard to achieve with good quantitative control for every fixed $i$, but can be handled when averaging over all cells.

\begin{lemma}\label{lem:paired-deficit}
Let $\Delta_\ell$ be as in \cref{def:deficit}. For all sufficiently large $n$, we have
\begin{equation}\label{eq:paired-deficit}
 \sum_i(\mu_i-s_i^-)_+\leq\Delta_k+\Delta_{n-k}.
\end{equation}
\end{lemma}

\begin{proof}
Since $\sum_j\mu_j=1$, it follows from
\cref{lem:counting-pairs} that
\begin{align*}
 \sum_i(\mu_i-s_i^-)_+
 \leq\sum_i\left(\sum_j\mu_i\mu_j
             -\sum_j a_{ij}^k a_{ji}^{n-k}\right)_+\leq\sum_{i,j}
       \big(\mu_i\mu_j-a_{ij}^k a_{ji}^{n-k}\big)_+.
\end{align*}

We use the elementary inequality
\[
 (uv-pq)_+\leq v(u-p)_++u(v-q)_+
\]
valid for all nonnegative real numbers $u,v,p,q$. Applying this inequality to each term in the above sum, we obtain
\begin{align*}
 \sum_i(\mu_i-s_i^-)_+\leq\sum_{i,j}\mu_i(\mu_j-a_{ij}^k)_+
      +\sum_{i,j}\mu_j(\mu_i-a_{ji}^{n-k})_+=\Delta_k+\Delta_{n-k},
\end{align*}
where the last equality follows from the definition of
$\Delta_\ell$ by interchanging $i$ and $j$ in the second sum.
\end{proof}

\begin{lemma}\label{lem:total-deficit}
There exist constants $C>0$ and $\eta>0$ such that, for all
sufficiently large $n$, we have
\[
 \sum_i(\mu_i-s_i^-)_+\leq C F_n,
 \qquad\text{where}\qquad
 F_n:=n\Omega(3e^{-\alpha n})+e^{-\eta n}.
\]
\end{lemma}

\begin{proof}
Recall that, by \eqref{eq:paired-deficit}, we have
\[
 \sum_i(\mu_i-s_i^-)_+\leq\Delta_k+\Delta_{n-k}.
\]
We apply \cref{lemma:rowdeficit} to both terms on the
right-hand side. Recall that $r=e^{-\alpha n}$ and that
$k$ and $n-k$ are both equal to $n/2+O(1)$. By our choice
of $\alpha$, there exists $\eta>0$ such that, for every
$\ell\in\{k,n-k\}$,
\[
 r+r^{-4}\lambda^\ell
   +r^{-2}(e^{\gamma'}\rho)^\ell
 \leq Ce^{-\eta n}.
\]
It follows from \cref{lemma:rowdeficit} that
\[
 \Delta_\ell\leq C\big(n\Omega(3e^{-\alpha n})
 +e^{-\eta n}\big)=CF_n.
\]
Combining the above estimates gives the desired inequality.
\end{proof}

\subsection{Proof of the main theorems}

We are now in a position to prove our Theorems \ref{thm:main}, \ref{thm:all} and \ref{thm:exponential}. We first
establish a lower bound for the distribution of  periodic points against positive test functions. One may assume at first that $0\leq \varphi \leq 1$. The upper bound follows by considering $1 - \varphi$ instead of $\varphi$ and using our good estimates on the number of isolated periodic points (\cref{prop:count} and \cref{lem:mass-periodic}).

In order to simplify the notation, put
\[
 \nu_{n,\gamma}^-:=
 \frac{1}{d^n}\sum_{x\in \mathbf A_{n,\gamma}}
 \delta_x
 \qquad\text{and}\qquad
 \nu_{n,\gamma}^+:=
 \frac{1}{d^n}\sum_{x\in\mathbf R_{n,\gamma}}
 \delta_x,
\]
where the sums take multiplicities into account as explained in \cref{{subsec:multipliers}}. Recall that,
with the notation introduced above, we have
$\nu_{n,\gamma}^-(\W_i)=s_i^-$.

\begin{lemma}\label{lem:lower-bound-periodic}
Let $0<\beta\leq 1$. There exists a constant $C_\beta>0$
such that, for every positive function
$\varphi\in\mathscr C^\beta(X)$ with
$\|\varphi\|_{\mathscr C^\beta}\leq 1$, we have
\[
 \langle\nu_{n,\gamma}^\pm,\varphi\rangle
 \geq \langle\mu^\pm,\varphi\rangle
 -C_\beta\big(F_n+e^{-\alpha\beta n}\big),
\]
where $F_n$ is the constant from \cref{lem:total-deficit}.
\end{lemma}

\begin{proof}
We give the proof for $\nu_{n,\gamma}^-$, the proof for
$\nu_{n,\gamma}^+$ being identical. As before, we write
$\mu=\mu^-$ and $\mu_i=\mu(W_i)$.

For each $i=1,\ldots,s$, denote by $c_i:= \inf_{W_i}\varphi$, with the convention that $ c_i=0$
if $\W_i$ is empty. Recall that the $\W_i$ form a partition
of $X$ and that their diameters are bounded by $6r$.
Hence, by the H\"older continuity of $\varphi$, we have that $ 0\leq\varphi(x)- c_i\leq(6r)^\beta$ for every $x\in \W_i$. 
It follows that
\begin{align*}
 \langle\nu_{n,\gamma}^-,\varphi\rangle
 &\geq\sum_i s_i^- c_i\\
 &=\sum_i\mu_i c_i
   -\sum_i(\mu_i-s_i^-) c_i\\
 &=\langle\mu,\varphi\rangle
   -\sum_i\int_{W_i}(\varphi- c_i)\,\d \mu
   -\sum_i(\mu_i-s_i^-) c_i.
\end{align*}

We estimate the last two terms separately. For the first one,
using the Hölder continuity of $\varphi$, we obtain
\[
 \sum_i\int_{K_i}(\varphi- c_i)\,\d\mu
 \leq (6r)^\beta\sum_i\mu_i
 =(6r)^\beta.
\]
For the second one, since $0\leq c_i\leq 1$, we obtain,
using \cref{lem:total-deficit},
\[
 \sum_i(\mu_i-s_i^-) c_i
 \leq\sum_i(\mu_i-s_i^-)_+
 \leq CF_n.
\]
Combining these estimates and recalling that $r=e^{-\alpha n}$
gives the desired inequality.
\end{proof}

We now estimate the total number of attracting and repelling
periodic points in terms of the constants $F_n$ defined in \cref{lem:total-deficit}.

\begin{lemma}\label{lem:mass-periodic}
We have
\[
 \frac{1}{d^n}\#\mathbf A_{n,\gamma}
 =1+O(F_n)
 \qquad\text{and}\qquad
 \frac{1}{d^n}\#\mathbf R_{n,\gamma}
 =1+O(F_n).
\]
Moreover,
\[
 \#\mathbf P_n
 -\#\mathbf A_{n,\gamma}
 -\#\mathbf R_{n,\gamma}
 =O(d^nF_n).
\]
\end{lemma}

\begin{proof}
Applying \cref{lem:lower-bound-periodic} to the constant
function $\varphi=1$ and observing that terms
in its proof involving $\varphi- c_i$ vanish, we obtain
\[
 \frac{1}{d^n}\#\mathbf A_{n,\gamma}
 \geq 1-CF_n
 \qquad\text{and}\qquad
 \frac{1}{d^n}\#\mathbf R_{n,\gamma}
 \geq 1-CF_n.
\]

On the other hand, by \cref{prop:count}, we have
\[
 \frac{1}{d^n}\#\mathbf P_n
 \leq 2+C\rho^n\leq 2+CF_n,
\]
where, for the last inequality, we decrease $\eta>0$
in the definition of $F_n$ if necessary (see \cref{lem:total-deficit}) to ensure that $e^{-\eta}\geq\rho$.

Using \eqref{eq:A+R}, it follows that
\begin{align*}
 \frac{1}{d^n}\#\mathbf A_{n,\gamma}
 &\leq \frac{1}{d^n}\#\mathbf P_n
       -\frac{1}{d^n}\#\mathbf R_{n,\gamma}\\
 &\leq 2+Ce^{-\eta n}-(1-CF_n)\\
 &\leq 1+C'F_n.
\end{align*}
The same argument gives the corresponding upper bound for
$\#\mathbf R_{n,\gamma}$. This proves the first
assertion of the lemma.

For the last assertion, combining the lower bounds for $\#\mathbf A_{n,\gamma}$ and $\#\mathbf R_{n,\gamma}$ with the upper bound for $\#\mathbf P_n$,
we obtain
\[
 0\leq\frac{1}{d^n}\big(
 \#\mathbf P_n
 -\#\mathbf A_{n,\gamma}
 -\#\mathbf R_{n,\gamma}\big)
 \leq CF_n.
\]
This finishes the proof.
\end{proof}

\begin{proof}[End of the proof of \cref{thm:main}]
Let $0<\beta\leq 1$ and let $\varphi\in\mathscr C^\beta(X)$.
By linearity, it is enough to consider positive functions
$\varphi$ with $\|\varphi\|_{\mathscr C^\beta}\leq 1$.
In particular, $0\leq\varphi\leq 1$.

By \cref{lem:lower-bound-periodic}, it remains to show that
\[
 \langle\nu_{n,\gamma}^\pm,\varphi\rangle
 \leq\langle\mu^\pm,\varphi\rangle
 +C_\beta\big(F_n+e^{-\alpha\beta n}\big).
\]
Applying \cref{lem:lower-bound-periodic} to $1-\varphi$
instead of $\varphi$, and observing that
$\|1-\varphi\|_{\mathscr C^\beta}\leq 2$, we obtain
\begin{align*}
 \langle\nu_{n,\gamma}^\pm,1\rangle
 -\langle\nu_{n,\gamma}^\pm,\varphi\rangle
 &=\langle\nu_{n,\gamma}^\pm,1-\varphi\rangle\\
 &\geq\langle\mu^\pm,1-\varphi\rangle
       -C_\beta\big(F_n+e^{-\alpha\beta n}\big)\\
 &=1-\langle\mu^\pm,\varphi\rangle
       -C_\beta\big(F_n+e^{-\alpha\beta n}\big).
\end{align*}
Since $\langle\nu_{n,\gamma}^\pm,1\rangle=1+O(F_n)$ by
\cref{lem:mass-periodic}, this gives the desired upper bound.

We have thus proved that
\[
 \big|\langle\nu_{n,\gamma}^\pm-\mu^\pm,\varphi\rangle\big|
 \leq C_\beta\big(F_n+e^{-\alpha\beta n}\big)
 \|\varphi\|_{\mathscr C^\beta}
\]
for every $\varphi\in\mathscr C^\beta(X)$.

Recall that $F_n=n\Omega(3e^{-\alpha n})+e^{-\eta n}.$ By \cref{prop:regularity}, for every $p>0$, there exists a
constant $C_p>0$ such that
\[
 \Omega(3e^{-\alpha n})\leq C_p n^{-p-1}.
\]
Consequently, increasing $C_p$ if necessary, we have
$F_n\leq C_p n^{-p}$. We conclude that
\[
 \big|\langle\nu_{n,\gamma}^\pm-\mu^\pm,\varphi\rangle\big|
 \leq C_{\beta,p}n^{-p}\|\varphi\|_{\mathscr C^\beta}
\]
for every $p>0$. This finishes the proof of the theorem.
\end{proof}

\begin{proof}[Proof of \cref{thm:all}]
By \cref{lem:mass-periodic}, the number of periodic points
outside $\mathbf R_{n,\gamma}$ and $\mathbf A_{n,\gamma}$,
counted with multiplicity, is bounded by $Cd^nF_n$.
Since $F_n=O(n^{-p})$ for every $p>0$, it follows from
\cref{thm:main} that
\[
 \left|\left\langle
 \frac{1}{d^n}\sum_{x\in\mathbf P_n}\delta_x
 -(\mu^++\mu^-),\varphi
 \right\rangle\right|
 \leq C_{p,\alpha}\frac{\|\varphi\|_{\mathscr C^\alpha}}{n^p}.
\]
The desired estimate now follows from \cref{prop:count},
which gives $\#\mathbf P_n=2d^n+O(d^n\rho^n)$.
\end{proof}

\cref{thm:exponential} follows easily from the above estimates.

\begin{proof}[Proof of \cref{thm:exponential}]
Under the additional assumption on $\mu^\pm$, we have
$\Omega(r)\leq Cr^\delta$. Hence,
\[
 F_n=n\Omega(3e^{-\alpha n})+e^{-\eta n}
 \leq Cne^{-\alpha\delta n}+e^{-\eta n},
\]
which is exponentially small. The result follows by repeating
the proofs of \cref{thm:main} and \cref{thm:all}.
\end{proof}

\section{Matings}\label{sec:matings}

Matings provide a unified framework for the study of rational
dynamics and Kleinian groups (see \cite{LM26} and the references
therein). In this section, we illustrate our main results with
the family of correspondences introduced by Bullett and Penrose
\cite{BP94} and subsequently studied by Bullett and Lomonaco
\cite{bullet-lomonaco-inventiones}, which realize matings between
quadratic rational maps and the modular group. We show that,
with one exception, these correspondences are eventually
non-weakly modular, that their equilibrium measures are H\"older
regular and that they are critically aperiodic for non-superstable
parameters. This will allow us to deduce \cref{thm:blm-intro}
from \cref{thm:exponential}, yielding a quantitative version of
the equidistribution theorem of Matus de la Parra \cite{Matus24}.

\smallskip

We follow \cite{bullet-lomonaco-inventiones} and use its definitions and notations. Let
\[
 Q(Z)=Z^3-3Z,\qquad
 J(Z)=J_a(Z)=\frac{(a+1)Z-2a}{2Z-(a+1)},
\]
where $a \in \C \setminus \{1\}$, and denote by $\cC=\operatorname{Cov}_0^Q$ the deleted covering
correspondence associated with $Q$. This is the correspondence
of bidegree $(2,2)$ obtained by removing the diagonal component
from the correspondence defined by $Q(z)=Q(w)$. Outside the fibers containing a critical point of $Q$, the correspondence
$\mathcal C$ sends a point to the two other points in the same fiber of $Q$. The automorphism $J_a$ is the M\"obius involution fixing
$1$ and $a$. The correspondence (mating) we consider is
\[
 F=F_a:=J_a\circ \cC.
\]
We will often omit the dependence on $a$ whenever there is no
risk of confusion.

One particularly interesting feature of these correspondences
is that, for suitable parameters, the
dynamical plane contains two copies of the filled Julia set
of a quadratic rational map, meeting at a parabolic fixed
point, while the dynamics on their complement is given by
the action of the modular group $\mathrm{PSL}_2(\mathbb Z)$. See \cite{bullet-lomonaco-inventiones} for the details. Thus, rational dynamics and Kleinian group actions coexist
within a single holomorphic dynamical system, providing a remarkable
illustration of Sullivan's dictionary.

Recall that a \emph{fundamental domain} for a holomorphic
correspondence $g$ on $\mathbb P^1$ is a maximal open set
$\Delta_g$ satisfying $\Delta_g\cap g(\Delta_g)=\varnothing$.
In particular, a fundamental domain for $\cC$ is a maximal
open set on which $Q$ is injective. We retain the standard notation $\Delta_g$, which should not be confused with the diagonal.

\begin{definition}
A pair $(\Delta_\cC,\Delta_J)$ of fundamental domains for $\cC$
and $J$, respectively, is called a \emph{Klein combination
pair} for $F_a$ if both domains are simply connected, bounded
by Jordan curves, and satisfy
\[
 \Delta_\cC\cup\Delta_J=\mathbb P^1\setminus\{1\}.
\]
The \emph{Klein combination locus} $\mathcal K$ is the set
of parameters $a\in\mathbb C\setminus\{1\}$ for which $F_a$
admits a Klein combination pair.
\end{definition}

Throughout this section, $a$ belongs to the Klein combination locus
$\mathcal K$. It was shown in \cite{bullet-lomonaco-inventiones} that $\mathcal K$ contains
the punctured closed disk
$\{a\in\mathbb C:|a-4|\leq 3\}\setminus\{1\}$.
In particular, $5\in\mathcal K$.  We make the standard choice of fundamental domains, namely $\Delta_{\mathcal C}$
is the region to the right of the hyperbola $x^2-y^2/3=1$, $x\geq1$,
and $\Delta_J$ is the exterior of the closed round disc centered on
the real axis whose boundary passes through $1$ and $a$.
See \cite[Section~3]{bullet-lomonaco-inventiones} for details. Throughout this section, fix $a\in\mathcal K$ and a Klein
combination pair $(\Delta_{\cC},\Delta_J)$ for $F_a$.
When $|a-4|\leq 3$ and $a\neq 1$, one may take the standard
pair as above.

Given $x\in\mathbb P^1$, by the definition of $\cC$, one has
\[
 \cC_*\delta_x=Q^*\delta_{Q(x)}-\delta_x.
\]
and $\cC = \cC^{-1}$. Notice that critical points of $Q$ are fixed points of $\cC$. For instance, since
$Q(Z)-2=(Z+1)^2(Z-2)$, we have $
 \cC_*\delta_{-1}=\delta_{-1}+\delta_2$  and $\cC_*\delta_2=2\delta_{-1}$. We will see that these particular values play a distinguished role.

\subsection{Weak modularity}
Let $n \geq 1$. Recall from the introduction that $F^n$ is weakly modular
if there exist probability measures $m_1,m_2$ on $\mathbb P^1$ such that
\begin{equation}\label{eq:blm-pullbacks}
 \pi_1^*m_1=\pi_2^*m_2\qquad\text{on }\Gamma_{F^n}.
\end{equation}

It was shown in \cite{Matus24} that $F_a$ is weakly modular
for every $a\in\mathcal K$. However, as we shall see below,
all its iterates of order $n\geq 2$ are non-weakly modular,
except when $a=5$. As will become apparent from the proof,
this is a consequence of the ping-pong dynamics
associated with the Klein combination pair.

\begin{proposition}\label{blm:wm}
Let  $n\geq 2$. Then $
 F_a^n$ is weakly modular if and only if $a=5$. In particular, for every $a \neq 5$, $F_a$ admits a canonical backward (resp. forward) invariant measure $\mu^+$ (resp. $\mu^-$).
\end{proposition}

 We observe that, since $F^{-1}=JFJ$, the two measure above are related by $\mu^-=J_*\mu^+$. The idea of the proof is to show that weak modularity of
$F^n$, for $n\geq 2$, imposes strong invariance properties
on the measure $m_1$, which are incompatible with the
geometry of the Klein combination pair, except for the
parameter $a=5$. 
More precisely, consider two points $x,x'$ having a common image $y$
under $F^n$. Away from the singular and ramification points
of the graph, \eqref{eq:blm-pullbacks} implies that the
local biholomorphism sending $x$ to $x'$ obtained by composing 
a branch of $F^n$ with a branch of $F^{-n}$ preserves
$m_1$. In other words, $m_1$ should be preserved by the local branches of $$R:=(F^n)^{-1}\circ F^n$$ and their compositions. Here, we omit the dependence on $n$ for simplicity. We
will use the dynamics of the correspondence $F$ to show that this
is impossible. We'll treat separately the cases where $m_1$ is diffuse or atomic.

\begin{lemma}\label{lem:blm-common-images}
Let $n\geq 2$. Then the
graphs of $R$ and $R^3$ contain those of $\cC$ and
$J\circ \cC\circ J$, respectively. More precisely, we have $\Gamma_\cC \leq \Gamma_R$ and $\Gamma_{J\circ \cC\circ J} \leq \Gamma_{R^3}$ as algebraic cycles.
\end{lemma}

\begin{proof}
In this proof, we omit the composition signs for simplicity. Observe that
$\Gamma_{\cC^2}=\Gamma_\cC+2\Delta$ and that
$\Gamma_R\geq\Gamma_{F^{-\ell}F^\ell}$ for every
$1\leq\ell\leq n$. Since $F^{-1}=\cC J$ and $J^2$ is the identity,
we obtain
\[
 \Gamma_R\geq\Gamma_{F^{-1}F}=\Gamma_{\cC^2}\geq\Gamma_\cC
 \qquad\text{and}\qquad
 \Gamma_R\geq\Gamma_{F^{-2}F^2}=\Gamma_{\cC J\cC^2J\cC}.
\]
Writing $R^3=RRR$ and applying the first inequality to the
two outer factors and the second one to the middle factor,
we obtain $\Gamma_{R^3}
 \geq\Gamma_{\cC(\cC J\cC^2J\cC)\cC}
 =\Gamma_{\cC^2J\cC^2J\cC^2}
 \geq\Gamma_{J\cC J}$, where in the last inequality we used that $\Gamma_{\cC^2}=\Gamma_\cC+2\Delta$.
\end{proof}

We will also use a simple geometric consequence of the Klein
combination condition. Let $(\Delta_\cC,\Delta_J)$ be a Klein
combination pair and put $D:=\mathbb P^1\setminus\Delta_J$.

\begin{lemma}\label{lem:blm-domain}
We have $D\cup J(D)=\mathbb P^1$ and $1\in D\cap J(D)$.
Moreover, $Q$ is injective on $D$ and neither $-1$ nor $\infty$
belongs to $D$.
\end{lemma}

\begin{proof}
Since $\Delta_J$ is a fundamental domain for $J$, the open sets
$\Delta_J$ and $J(\Delta_J)$ are disjoint. Taking complements gives
the first assertion. The point $1$ belongs to the boundary of
$\Delta_J$ and is fixed by $J$. By the Klein combination condition,
$D\setminus\{1\}\subseteq\Delta_\cC$, where $Q$ is univalent.
In particular, the critical points $-1$ and $\infty$ of $Q$
do not belong to $D$. It remains to check that no other point
of $D$ has the same image under $Q$ as $1$. This follows from the facts that
$Q^{-1}(Q(1))=\{1,-2\}$ and  $-2\notin D$
(see \cite[Remark~2.9]{Matus24}).
\end{proof}

We first use Lemmas \ref{lem:blm-common-images} and \ref{lem:blm-domain} to rule out
the existence of diffuse modular measures.

\begin{lemma}\label{lem:blm-diffuse}
Let $n\geq 2$ and let $m_1,m_2$ be probability measures
satisfying \eqref{eq:blm-pullbacks}. Then $m_1$ has an atom.
\end{lemma}

\begin{proof}
Assume by contradiction that $m_1$ has no atoms. 
\medskip

\noindent \underline{\textit{Claim 1:}} The local branches of $\cC$ preserve both $m_1$
and $J_*m_1$.

\medskip

\noindent \textit{Proof of claim:}  Let $\tau:U\to V$ be a biholomorphic branch of $F^n$ whose
graph avoids the singular points of $\Gamma_{F^n}$ and the
ramification points of both projections. It follows from
\eqref{eq:blm-pullbacks} that
\[
 m_1(A)=m_2(\tau(A))
 \qquad\text{for every Borel set }A\subseteq U.
\]
If $\tau':U'\to V$
is another such branch with the same image, we have
\[
 m_1(A)=m_2(\tau(A))
 =m_1\big((\tau')^{-1}\circ\tau(A)\big).
\]
In other words, $(\tau')^{-1}\circ\tau$ is a local
biholomorphic branch of $R$ preserving $m_1$. It follows that the local branches of $R$, and hence those
of $R^3$, preserve $m_1$ outside a finite set (where local
biholomorphic branches may fail to be well defined). As
$m_1$ has no atoms, these exceptional points have zero
$m_1$-measure.

By \cref{lem:blm-common-images}, $\Gamma_R\geq\Gamma_\cC$ and $\Gamma_{R^3}\geq\Gamma_{J\cC J}$.
Consequently, the local branches of $\cC$ and $J\cC J$ also preserve
$m_1$. Since $J$ is an involution, this means that the
local branches of $\cC$ preserve both $m_1$ and $J_*m_1$. This proves the claim. \hfill $\square$

\medskip

\noindent \underline{\textit{Claim 2:}} Let $m$ denote either $m_1$ or $J_*m_1$. Then, $m(D)\leq\frac13$.

\medskip

\noindent\textit{Proof of the claim.}
Let $U$ be a small disk avoiding the critical values of $Q$
and let $g_1,g_2,g_3$ be the three inverse branches of $Q$
on $U$. By definition, the map
$g_j\circ g_i^{-1}$ is a local branch of $\cC$ for $i\neq j$. Hence, by Claim 1, for
every Borel set $A\subseteq U$, the three sets $g_i(A)$
have the same $m$-measure. Since their disjoint union is
$Q^{-1}(A)$, we obtain
\[
 m(g_i(A))=\frac13(Q_*m)(A),\qquad i=1,2,3.
\]

On the other hand, by \cref{lem:blm-domain}, $Q$ is injective
on $D$. Thus, the  sets
$A_i:=\{t\in A:g_i(t)\in D\}$, $i=1,2,3$, are pairwise
disjoint. It follows that
\begin{align*}
 Q_*(\mathbf 1_D m)(A)
 =m(D\cap Q^{-1}(A)) =\sum_{i=1}^3m(g_i(A_i)) =\frac13\sum_{i=1}^3(Q_*m)(A_i)\leq\frac13(Q_*m)(A).
\end{align*}
Since this estimate holds locally outside the critical values
of $Q$ and, by assumption, the critical fibers have zero $m$-measure, we deduce
that $Q_*(\mathbf 1_D m)\leq\frac13 Q_*m$. Comparing the total
masses gives $m(D)\leq 1/3$, as claimed. \hfill $\square$

\medskip

Finally, recall that $D\cup J(D)=\mathbb P^1$. Applying
Claim 2 to both $m_1$ and $J_*m_1$, we obtain
\[
 1 = m_1(\mathbb P^1) \leq m_1(D)+m_1(J(D))
 =m_1(D)+(J_*m_1)(D)\leq\frac23.
\]
This contradiction proves the lemma.
\end{proof}

We now use the existence of an atom of $m_1$ to construct
a finite set which is simultaneously invariant under the
two correspondences $\cC$ and $J$.

\begin{lemma}\label{lem:blm-atoms}
Let $n\geq 2$ and let $m_1,m_2$ be probability measures
satisfying \eqref{eq:blm-pullbacks}. There exists a nonempty finite set
$T\subset\mathbb P^1$ such that
\[
 J(T)=T\qquad\text{and}\qquad Q^{-1}(Q(T))=T.
\]
\end{lemma}

\begin{proof}
We first construct a nonempty finite set $E$ which is
invariant under $R$. Recall that, by \cref{lem:blm-diffuse},
the measure $m_1$ has at least one atom. For every $(x,y)\in\Gamma_{F^n}$, it follows from
\eqref{eq:blm-pullbacks} that
\[
 e_1(x,y)m_1(\{x\})=e_2(x,y)m_2(\{y\}),
\]
where $e_j(x,y)$ denotes the local degree of $\pi_j$ at
$(x,y)$, summed over all local branches of $\Gamma_{F^n}$
through $(x,y)$.
In particular, $x$ is an atom of $m_1$ if and only if $y$
is an atom of $m_2$.

Denote by $\mathscr S$ the union of the singular points of
$\Gamma_{F^n}$ and the ramification points of the two projections.
Outside $\mathscr S$, we have $e_1(x,y)=e_2(x,y)$ and hence
$m_1(\{x\})=m_2(\{y\})$. Since $\mathscr S$ is finite, we
can choose $\varepsilon>0$ sufficiently small so that
$m_1(\{x\})\geq\varepsilon$ if and only if
$m_2(\{y\})\geq\varepsilon$ for every $(x,y)\in\Gamma_{F^n}$.
Indeed, it suffices to choose $\varepsilon$ smaller than
every nonzero value of $m_1(\{x\})$ and $m_2(\{y\})$ with
$(x,y)\in\mathscr S$, since these two masses vanish simultaneously.

Let $E:=\{x\in\mathbb P^1:m_1(\{x\})\geq\varepsilon\}$. Decreasing $\varepsilon$ if necessary, we may assume that
$E$ is nonempty. Clearly, $E$ is finite since $m_1$ is a
probability measure. We claim that $R(E)\subseteq E$. Indeed, let $x\in E$
and $x'\in R(x)$. By definition of $R$, there exists
$y\in F^n(x)\cap F^n(x')$. By our choice of $\varepsilon$,
we have that $m_1(\{x\})\geq\varepsilon$, so $m_2(\{y\})\geq\varepsilon$ and $m_1(\{x'\})\geq\varepsilon$. Thus $x'\in E$, as claimed.

By \cref{lem:blm-common-images}, we deduce that $\cC(E)\subseteq E$ and $J\cC J(E)\subseteq E$. Applying $J$ to the second inclusion gives
$\cC(J(E))\subseteq J(E)$. Thus, both $E$ and $J(E)$ are
invariant under $\cC$. It remains to put $T:=E\cup J(E)$. Clearly, $T$ is a
nonempty finite set satisfying $J(T)=T$ and $\cC(T)\subseteq T$.
Since $\{x\}\cup\cC(x)=Q^{-1}(Q(x))$ for every
$x\in\mathbb P^1$, we obtain $Q^{-1}(Q(T))=T$, as desired.
\end{proof}

The next lemma shows that the existence of a set $T$ as in
\cref{lem:blm-atoms} determines the parameter $a$ uniquely.
The argument is similar to the one in the proof of
\cref{lem:blm-diffuse}, with the counting measure on $T$
playing the role of the measure $m_1$. The difference is
that we now need to take into account the critical fibers
of $Q$.

\begin{lemma}\label{lem:blm-exceptional}
Let $a\in\mathcal K$. Assume that there exists a nonempty
finite set $T\subset\mathbb P^1$ such that
\[
 J(T)=T\qquad\text{and}\qquad Q^{-1}(Q(T))=T.
\]
Then $T=\{-1,2\}$ and $a=5$.
\end{lemma}

\begin{proof}
Throughout this proof, we count points without multiplicity.
Recall from \cref{lem:blm-domain} that $D\cup J(D)=\mathbb P^1$.
Since $J(T)=T$, we have
\begin{equation}\label{eq:blm-count-domain}
 \#T\leq\#(T\cap D)+\#(T\cap J(D))=2\#(T\cap D).
\end{equation}

On the other hand, since $Q^{-1}(Q(T))=T$, the set $T$ is
a disjoint union of fibers of $Q$. By \cref{lem:blm-domain},
each of these fibers contains at most one point of $D$.
Moreover, every fiber contains at least two distinct points,
except for $\{\infty\}$, which is disjoint from $D$. Hence,
\begin{equation}\label{eq:blm-count-fibers}
 2\#(D\cap Q^{-1}(t))\leq\#Q^{-1}(t)
 \qquad\text{for every }t\in Q(T).
\end{equation}
Summing over $t\in Q(T)$, we obtain
$2\#(T\cap D)\leq\#T$.

It follows that the inequalities
\eqref{eq:blm-count-domain} and \eqref{eq:blm-count-fibers} are both equalities.
Equality in \eqref{eq:blm-count-domain} implies that
$T\cap D\cap J(D)=\varnothing$, whereas equality in
\eqref{eq:blm-count-fibers} implies that every fiber contained
in $T$ consists of exactly two distinct points, one of which
belongs to $D$.

There are only two such fibers, as is seen from the identities $ Q(Z)+2=(Z-1)^2(Z+2)$ and $ Q(Z)-2=(Z+1)^2(Z-2)$. Since $1\in D\cap J(D)$, the fiber $\{1,-2\}$ cannot be
contained in $T$. Thus $T=\{-1,2\}$.

Finally, since $-1\notin D$, we have $-1\in J(D)$ and hence
$J(-1)\in T\cap D=\{2\}$. Consequently,
\[
 J(-1)=\frac{3a+1}{a+3}=2,
\]
which gives $a=5$.
\end{proof}

It remains to show that, for the exceptional parameter $a=5$,
the existence of the invariant fiber $\{-1,2\}$ indeed gives
rise to weak modularity of all the iterates of $F_a$.

\begin{lemma}\label{lem:blm-converse}
Assume that $a=5$. Then, for every $n\geq 1$, the
correspondence $F^n$ is weakly modular. More precisely,
the probability measures
\[
 m_1=\frac{2^n\delta_{-1}+\delta_2}{2^n+1}
 \qquad\text{and}\qquad
 m_2=\frac{\delta_{-1}+2^n\delta_2}{2^n+1}
\]
satisfy \eqref{eq:blm-pullbacks}.
\end{lemma}
\begin{proof}
We only sketch the main steps of the proof, leaving the details to the reader.
Since $J$ exchanges $-1$ and $2$, the fiber $\{-1,2\}$ of $Q$
is completely invariant under $F$. Moreover, a straightforward
induction gives $(F^n)_*\delta_{-1}=\delta_{-1}+(2^n-1)\delta_2$ $(F^n)_*\delta_2=2^n\delta_2$. Using these identities and the fact that $F^{-n}=JF^nJ$,
one readily checks that both $\pi_1^*m_1$ and $\pi_2^*m_2$
are equal to $\frac{2^n}{2^n+1}$ times $\delta_{(-1,-1)}+(2^n-1)\delta_{(-1,2)}+\delta_{(2,2)}
 \big)$.
\end{proof}

\cref{blm:wm} now follows easily from the combination of the above lemmas.

\begin{proof}[Proof of \cref{blm:wm}]
 Assume that $F_a^n$ is weakly modular for
some $n\geq 2$ and let $m_1,m_2$ be probability measures
satisfying \eqref{eq:blm-pullbacks}. By
\cref{lem:blm-diffuse}, $m_1$ has an atom. It follows from
\cref{lem:blm-atoms,lem:blm-exceptional} that this is only possible if $a=5$.
Conversely, if $a=5$, then every iterate of $F_a$ is weakly
modular by \cref{lem:blm-converse}. The existence of $\mu^\pm$ is a direct consequence of \cref{prop:equidistribution}. This was proved independently in \cite{Matus24}.
\end{proof}

\subsection{Regularity of $\mu^\pm$}

Let $\mu^\pm$ be the canonical measures obtained above. Note that these were obtained in 
\cite[Theorem~1.2]{Matus24} by a different method. 
\begin{proposition}\label{blm:holder}
For every $a\in\mathcal K$, the measures $\mu^\pm$ are  H\"older regular. More precisely,
there exist constants $C,\delta>0$, depending on $a$, such that
\[
 \Omega(r) \leq C r^\delta,\qquad 0<r<1,
\]
where $\Omega$ is the measure regularity function (\cref{def:measure-regularity}).
\end{proposition}

\begin{proof} It follows from \cite[Theorem~B]{bullet-lomonaco-inventiones}
and the equidistribution of images and preimages (\cref{prop:equidistribution} or \cite[Theorem~1.2]{Matus24}) that  there exist a quadratic rational map $P_A(z)=z+1/z+A$ and a
quasiconformal homeomorphism $h$ defined on a neighborhood of the backward limit set
$\Lambda_{a,-}$ such that $ h_*\mu^+=m_A$, where $m_A$ denotes the equilibrium measure of $P_A$. Moreover, as noted above, we have $\mu^-=J_*\mu^+$.

It is well known that there exists $\alpha>0$ such that
$m_A(\B(x,r))\lesssim r^\alpha$ uniformly in $x$, see e.g.\
\cite[Theorem~1.39]{dinh-sibony:cime}.
On the other hand, since $h$ is quasiconformal, it is
$\beta$-H\"older on the compact set
$\operatorname{supp}\mu^+=\partial\Lambda_{a,-}$ for some
$\beta>0$. Consequently, the image under $h$ of
$\B(x,r)\cap\operatorname{supp}\mu^+$ has diameter
$O(r^\beta)$, and therefore $ \mu^+(\B(x,r))\lesssim r^{\alpha\beta}$. The same estimate holds for $\mu^-$ since $J$ is bi-Lipschitz. This proves the desired estimate with $\delta=\alpha\beta$.
\end{proof}

We notice that the above result also applies to the exceptional parameter $a=5$, even though every iterate of the associated correspondence is weakly modular.

\subsection{Critical aperiodicity}

We now determine for which parameters $a \in \mathcal K$ the correspondence $F_a$
is critically aperiodic. Following \cite[Section~5]{Matus24}, we say that a parameter
$a\in \mathcal K$ is \emph{superstable} if $F_a$ admits a periodic orbit
$x_0,\ldots,x_n=x_0$ such that $(x_j,x_{j+1})$ is a critical
point of the second projection $\pi_2|_{\Gamma_{F_a}}$
for some $0\leq j<n$. As observed in \cite{Matus24}, this
is equivalent to the critical point $-1$ of the restriction
$f_a:=F_a|_{\Lambda_{a,-}}$ being periodic. More explicitly, the set of superstable parameters is given by
\[
    S:=\bigcup_{n\geq1}
    \left\{a\in \mathcal K:
    -1\in F_a^{n-1}\big(J_a(2)\big)\right\}.
\]
For instance, $a=5$ is a superstable parameter of period one
and $a=(3+\sqrt{33})/2$ is a superstable parameter of period
two. Under the homeomorphism between the
Mandelbrot set $\mathcal M$ and the modular Mandelbrot set
$\mathcal M_\Gamma$, the superstable parameters correspond
to the centers of the hyperbolic components of $\mathcal M$
(see \cite[Section~5]{Matus24}). In particular, $\mathcal S$
is countable.

\begin{proposition}\label{prop:blm-aperiodic}
Let $a\in\mathcal K$. Then $F_a$ is critically aperiodic if
and only if $a$ is not superstable.
\end{proposition}

\begin{proof}
Recall that the graph $\Gamma_\cC$ of $\cC$ is given in affine coordinates
by the equation
\[
 Z^2+ZW+W^2=3.
\]
A direct computation shows that the critical values of both $\pi_1|_{\Gamma_\cC}$ and $\pi_2|_{\Gamma_\cC}$ are $-2$ and $2$. Notice that the only singular point of $\Gamma_\cC$ is
$(\infty,\infty)$, which is an ordinary double point so it does not contribute to $B_1$ or $B_2$. Since $F=J\cC$, we obtain $B_1=\{-2,2\}$ and $B_2=\{J(-2),J(2)\}$.
Here we consider the projections on the normalization of
the graph. Observe also that, since $F^{-1}=JFJ$, a point
$x$ is periodic for $F$ if and only if $J(x)$ is periodic
for $F$. Thus, it suffices to study the periodicity of the
points in $B_2$.

We first show that $-2$ is not periodic. Recall from
\cref{lem:blm-domain} that $1\in D$ and $-2\notin D$.
Moreover, by the Klein combination condition, we have
$F(D)\subseteq D$ (see also \cite[Remark~2.9]{Matus24}).
Since $F(-2)=\{1\}$, we deduce that $F^n(-2)\subseteq D$ for every $n\geq 1$. Consequently, neither $-2$ nor $J(-2)$
is periodic.

It remains to consider the periodicity of $J(2)$. Observe
that $ F^{-1}(J(2))=\{-1\}$ and that $(-1,J(2))$ is a critical point of the second
projection. Hence, if $J(2)$ is periodic, every periodic
orbit through $J(2)$ necessarily contains this critical
point. Conversely, since $J(-2)$ is not periodic, every
superstable orbit must contain $J(2)$. We conclude that
$F_a$ is critically aperiodic if and only if $a$ is not
superstable.
\end{proof}

We can now apply our main results to the family $(F_a)_{a \in \mathcal K}$. In particular, we
obtain an exponential speed of convergence in the
equidistribution theorem of \cite[Theorem~1.3]{Matus24},
for non-superstable parameters. We also obtain the
equidistribution of attracting and repelling periodic
points separately.

\begin{theorem}\label{thm:blm-equidistribution}
Let $a\in\mathcal K$ be a non-superstable parameter and
let $\mu^+$ and $\mu^-$ be the equilibrium measures of $F_a$.
Then there exist constants $\gamma>0$ and $0<\theta<1$ such
that, for every $0<\alpha\leq 1$, there exists a constant
$C_\alpha>0$ satisfying
\[
 \left|\left\langle
 \frac{1}{2^n}\sum_{x\in\mathbf R_{n,\gamma}}\delta_x
 -\mu^+,\varphi
 \right\rangle\right|
 \leq C_\alpha\theta^{\alpha n}
 \|\varphi\|_{\mathscr C^\alpha} \quad \text{and} \quad
 \left|\left\langle
 \frac{1}{2^n}\sum_{x\in\mathbf A_{n,\gamma}}\delta_x
 -\mu^-,\varphi
 \right\rangle\right|
 \leq C_\alpha\theta^{\alpha n}
 \|\varphi\|_{\mathscr C^\alpha}
\]
for every $\varphi\in\mathscr C^\alpha(\mathbb P^1)$.
Moreover,
\[
 \left|\left\langle
 \frac{1}{\#\mathbf P_n}\sum_{x\in\mathbf P_n}\delta_x
 -\frac12(\mu^++\mu^-),\varphi
 \right\rangle\right|
 \leq C_\alpha\theta^{\alpha n}
 \|\varphi\|_{\mathscr C^\alpha}.
\]
\end{theorem}

\begin{proof}
Observe first that $a\neq 5$, since for $a=5$ the point
$-1$ is a fixed critical point of a local branch of $F_a$.
Hence, by \cref{blm:wm}, the correspondence $F_a$ is
eventually non-weakly modular. Moreover, by
\cref{prop:blm-aperiodic}, it is critically aperiodic.
Finally, by \cref{blm:holder}, the equilibrium measures
$\mu^\pm$ are H\"older regular. The result therefore follows directly
from \cref{thm:exponential}.
\end{proof}

\begin{remark}
An alternative approach to \cref{thm:blm-intro} would be to
combine the quasiconformal conjugacy of Bullett and Lomonaco
with the results of \cite{DDK25} applied to the quadratic rational map $P_A$. We have
chosen the present approach in order to illustrate the
applicability of our general results. The methods developed
in this section should also apply to the more general class
of correspondences studied by Bullett in \cite{Bullett00} and  in Bullett-Lomonaco-Lyubich-Mukherjee \cite{BLLM26},
although some additional work is required.
\end{remark}

\printbibliography[heading=bibliography,title={References}]

\end{document}

%% file: macros.tex
\newcommand*{\B}{\mathbb{B}}

\newcommand*{\C}{\mathbb{C}}
\newcommand*{\D}{\mathbb{D}}
\newcommand*{\R}{\mathbb{R}}

\newcommand*{\W}{\mathbb{W}}

\DeclareMathOperator{\supp}{supp}
\DeclareMathOperator{\dist}{dist}

\DeclareMathOperator{\vol}{vol}

\renewcommand*{\d}{\mathop{}\!\mathrm{d}}

\newcommand*{\cC}{\mathcal{C}}

\newcommand*{\cS}{\mathcal{S}}

\newcommand*{\Area}{\operatorname{Area}}
\newcommand*{\core}{\mathrm{core}}

\theoremstyle{plain}
\newtheorem{theorem}{Theorem}[section]

\newtheorem{mainthm}{Theorem}

\crefname{mainthm}{Theorem}{Theorems}
\Crefname{mainthm}{Theorem}{Theorems}

\newcommand*{\newsharedtheorem}[2]{%
  \newaliascnt{#1}{theorem}%
  \newtheorem{#1}[#1]{#2}%
  \aliascntresetthe{#1}%
}

\newsharedtheorem{lemma}{Lemma}
\newsharedtheorem{proposition}{Proposition}
\newsharedtheorem{corollary}{Corollary}

\theoremstyle{definition}
\newsharedtheorem{definition}{Definition}
\newtheorem*{definition*}{Definition}
\newsharedtheorem{example}{Example}

\theoremstyle{remark}
\newsharedtheorem{remark}{Remark}

\theoremstyle{plain}

\crefname{theorem}{Theorem}{Theorems}
\Crefname{theorem}{Theorem}{Theorems}
\crefname{lemma}{Lemma}{Lemmas}
\Crefname{lemma}{Lemma}{Lemmas}
\crefname{proposition}{Proposition}{Propositions}
\Crefname{proposition}{Proposition}{Propositions}
\crefname{corollary}{Corollary}{Corollaries}
\Crefname{corollary}{Corollary}{Corollaries}
\crefname{definition}{Definition}{Definitions}
\Crefname{definition}{Definition}{Definitions}
\crefname{example}{Example}{Examples}
\Crefname{example}{Example}{Examples}
\crefname{remark}{Remark}{Remarks}
\Crefname{remark}{Remark}{Remarks}